\documentclass{amsart}
\usepackage[utf8]{inputenc}
\usepackage{calligra}
\usepackage{mathrsfs}
\usepackage{bbm}
\usepackage{xcolor}
\usepackage{verbatim}
\usepackage{tikz-cd}
\usepackage[margin=1in, headheight=14.5pt]{geometry}
\usepackage[pagebackref]{hyperref}
\usepackage{cleveref}
\usepackage{comment}
\usepackage[pagebackref]{hyperref}
\usepackage{amsmath}
\usepackage{amssymb}
\usepackage{amsthm}
\usepackage{amscd}

\usepackage[all]{xy}
\usepackage[utf8]{inputenc}
\usepackage[T1]{fontenc}   
\usepackage{enumerate}
\usepackage{color}
\usepackage{url}
\hypersetup{colorlinks=true} 

\usepackage{longtable}
\newcommand{\Z}{\mathbb{Z}}
\newcommand\Cid{\operatorname{CI-id}}
\newcommand\cdim{\operatorname{CI-dim}}
\newcommand\uCid{\operatorname{CI*-id}}

\numberwithin{equation}{section}

\DeclareMathOperator{\Tor}{Tor}

\DeclareMathOperator{\Ext}{Ext}
\DeclareMathOperator{\im}{im}
\DeclareMathOperator{\coker}{coker}

\DeclareMathOperator{\supp}{supp}

\DeclareMathOperator{\Spec}{Spec}

\DeclareMathOperator{\Supp}{Supp}

\DeclareMathOperator{\Hom}{\operatorname{Hom}}

\DeclareMathOperator{\m}{\mathfrak{m}}

\newcommand{\sD}{\operatorname{\mathsf{D}}}
\newcommand{\rb}{\square}
\newcommand{\rf}{\mathsf{f}}
\newcommand{\Dbf}{\sD_\rb^\rf}
\newcommand{\Db}{\sD_\rb}
\newcommand{\Dlb}{\sD_{\sqsubset}}

\newcommand{\Drb}{\sD_{\sqsupset}}

\newcommand{\Df}{\sD^\rf}

\DeclareMathOperator{\pd}{pd}
\DeclareMathOperator{\id}{id}
\DeclareMathOperator{\depth}{depth}
\newcommand{\ldt}{\otimes^\mathbf{L}}

\newtheorem{theorem}{Theorem}[section]

\newtheorem{lemma}[theorem]{Lemma}
\newtheorem{proposition}[theorem]{Proposition}
\newtheorem{corollary}[theorem]{Corollary}

\theoremstyle{definition}

\newtheorem{definition}[theorem]{Definition}
\newtheorem{remark}[theorem]{Remark}

\newtheorem{example}[theorem]{Example}

\newtheorem*{acknowledgment}{Acknowledgment}
\newtheorem*{AIDisclosure}{AI Disclosure}

\newcommand\RHom{\operatorname{\mathbf{R}Hom}}

\DeclareMathOperator{\Hdim}{H-dim}

\title{On Tor modules and derived tensor products of finite homological dimension}
\author{Victor H. Jorge-Pérez, Kaito Kimura,  Victor D. Mendoza-Rubio, and Igor J. Nascimento}

\address{Universidade de S{\~a}o Paulo -
ICMC, Caixa Postal 668, 13560-970, S{\~a}o Carlos-SP, Brazil}
\email{vhjperez@icmc.usp.br}

\address{Department of Mathematics, Purdue University, 150 N. University Street, West Lafayette, IN 47907, USA}
\email{m21018b@gmail.com}

\address{Instituto de Matemática e Estatística, Universidade de São Paulo, 1010 Rua do Matão, São
Paulo, Brazil}
\email{vicdamenru@gmail.com}

\address{Universidade Federal do Paran\'{a}, 86900-000, Jandaia do Sul-PR, Brazil}
\email{igorjdnascimento@gmail.com}


\begin{document}

\begin{abstract}
We study the implications of having Tor modules or derived tensor products of finite homological dimension, and especially investigate how the finiteness of homological dimensions of the derived tensor products (resp. certain Tor modules) influences the homological dimensions of the complexes (resp. modules) from which these derived tensor products (resp. Tor modules) arise. When a derived tensor product and one of its factors both have finite Gorenstein injective dimension, we prove that a certain tensor evaluation map is an isomorphism in the derived category. Also, we provide a duality for Tor modules of finite homological dimension in analogy to a recent duality for Ext modules by Holanda, Jorge-Pérez and Mendoza-Rubio. Furthermore, under suitable conditions, we study cases where a tensor product and one of its factors have finite homological projective (resp. injective) dimension. In addition, we obtain a result concerning tensor products of finite complete intersection dimension under a certain Tor-vanishing condition, strengthening a result by Celikbas, Dey and Kobayashi. 
\end{abstract}

\maketitle

\section{Introduction}

In Commutative Algebra, several results address the implications of finiteness of  homological dimensions of (derived) Hom complexes or some of its homologies, that is Ext modules.  Most of these results show how such an assumption can influence the finiteness of the homological dimensions of at least one of the modules or complexes from which the derived Hom complex or Ext modules are formed. For derived Hom complexes, early results 
in this line follow from a result by Foxby  \cite[Theorem 4.1]{IsomorphismsBetweenComplexesWithApplicationsTtheHomologicalTheoryOfModules},  and further results can be found in the introduction and main text of \cite{FinitennesofHomologicaldimensionsofRHomcomplexes} as well as in \cite{HomologicalDimensionsOfDerivedHomComplexes}.  On the other hand, in \cite{ARCandFiniteInjectiveDimensionOfHom}, the authors study some consequences of Hom modules with finite injective dimension, and subsequently further work in this direction has been addressed considering in addition other homological dimensions; see \cite{AuslanderReitenCinjetivadimensionVanishingofExt, FiniteHomologicalDimensionOfHomv3, OnModulesWhoseDualIsOfFiniteGorensteinDimension, HomologicalDimensionsTheGorensteinPropertyAndSpecialCasesOfSomeConjectures,ARCForModulesWhoseSelfDualHasFiniteCompleteIntersectionDimensionv2}. In addition, recent work has considered finiteness conditions on the homological dimensions not only of Hom modules but also of certain higher Ext modules \cite{GorensteinringsviahomologicaldimensionsandsymmetryinvanishingofExtandTatecohomology, NumericalApectsofComplexesOfFiniteHomologicalDimensions, FinitenessOfHomologicalDimensionOfExtModules,FinitennesofHomologicaldimensionsofRHomcomplexes}. 

The derived Hom–tensor adjunction, which gives rise to Matlis duality between
Ext and Tor, motivates our study of the implications of having Tor modules or derived tensor products of finite homological dimension, and particularly to investigate how the finiteness of homological dimensions of the derived tensor products (resp. certain Tor modules) influences the homological dimensions of the complexes (resp. modules) from which these derived tensor products (resp. Tor modules) arises.

It should be noticed that there are various results about consequences of derived tensor product with finite homological dimension. For example, if $R$ is a Noetherian commutative local ring and $M$ and $N$ are non-acyclic complexes in $\Dbf(R)$, it follows from a Foxby result \cite[Theorem 4.2]{IsomorphismsBetweenComplexesWithApplicationsTtheHomologicalTheoryOfModules} 
that if $\operatorname{pd}_R (M \ldt_R N)<\infty$, then $\operatorname{pd}_R M<\infty$ and $\operatorname{pd}_R N<\infty$; while if $\operatorname{id}_R (M \ldt_R N)<\infty$ and $\operatorname{pd}_R M<\infty$, then $\operatorname{id}_R N<\infty$ . Moreover,  known results regarding consequences of finite homological dimension of derived tensor product when one of its factors has finite projective dimension or finite injective dimension can be found in or deduced from \cite{GdimensionOverLocalHomomorphisms,AscentPropertiesOfAuslanderCategories,ReflexivityAndRigidityForComplexesI,CompleteIntersectionDimensionsForComplexes,CompleteIntersectionDimensionsandFoxbyClasses,RelationsBetweenSemidualizingComplexes,HomologicalDimensionsOfDerivedHomComplexes}, and we collect some of these results in  Remarks \ref{revision} and \ref{reaas}.  Additionally, it should be mentioned that finiteness of the projective dimension of tensor products has been studied in \cite{OnTheProjectiveDimensionOfTensorProductsOfModules}.

In this paper, the homological dimensions considered are projective dimension, complete intersection dimension, and Gorenstein projective dimension, which we refer here as homological projective dimensions. We also consider their injective counterparts, that is injective dimension, complete intersection injective dimension and  Gorenstein injective dimension, which we refer as homological injective dimensions.  We now outline the main directions of our study and describe the organization of this paper.

In Section 2 our focus is on the consequences of having finite homological dimension of derived tensor product, mainly when one of the factors has also finite homological dimension.  The theorem stated below is one of our main tools and the main result of this part.

\begin{theorem}[See Theorem \ref{isot}] \label{isotINT}
Let $R$ be a  Noetherian ring with dualizing complex $D$, and let $M$ and $N$ be complexes in $\sD(R)$. If $M \ldt_R N$ and $N$  have finite Gorenstein injective dimension, then the tensor evaluation map
$$M \ldt_R \RHom_R(D, N) \longrightarrow \RHom_R(D, M \ldt_R N)$$
is an isomorphism in $\sD(R)$. 
\end{theorem}
Various conditions are known under which tensor and Hom evaluation maps in the derived category of $R$ are isomorphisms, and Theorem \ref{isotINT} provides a new such condition for a particular tensor evaluation map. Consequences of this result are explored in the same section for obtaining several implications regarding finiteness of homological injective dimensions of the derived tensor product and one of its factors; 
see Corollaries \ref{seff1}, \ref{cor2edx}, \ref{eswx} and \ref{2341m}.  Also,  we establish initial results concerning Tor modules of finite homological dimension in Theorem \ref{cor1}, which offer finiteness criteria for   homological dimensions.

In Section 3, we focus on Tor modules of finite homological dimension with the following goal: To establish a duality for Tor modules analogous to that of \cite[Theorem 4.6]{OnExtensionModulesOfFiniteHomologicalDimension}, the main result of \cite{OnExtensionModulesOfFiniteHomologicalDimension}. Our main result in that section is stated below. Here we use the notation $\operatorname{H-dim}$ for $\operatorname{pd}$, $\operatorname{Gpd}$ and $\operatorname{CI-dim}$ and $\operatorname{Hid}$ for their respective counterparts. %When dealing with finitely generated modules, we write $\operatorname{G-dim}$ in place of $\operatorname{Gpd}$.

\begin{theorem}[See Theorem  \ref{mainteo2}] \label{mainteo2INT} Assume that $R$ is a Cohen--Macaulay local ring with canonical module $\omega$, and let $n$ be a non-negative integer. Let $M$ be a finitely generated $R$-module and let $N$ be an $R$-module such that $\mathrm{Gid}_R N < \infty$. Then the following conditions are equivalent:
\begin{enumerate}
  \item $\mathrm{Hid}_R\!\Tor^R_i(M,N) < \infty$ for all $0 \le i \le n$.
  \item $\operatorname{H-dim}_R\!\Tor^R_i(M, \operatorname{Hom}_{R}(\omega,N)) < \infty$ for all $0 \le i \le n$.
\end{enumerate}
In any case, we have natural isomorphisms
$$\operatorname{Tor}_i^R(M, \operatorname{Hom}_{R}(\omega,N))\cong \operatorname{Hom}_R(\omega,\operatorname{Tor}_i^R(M,N)).$$
for all $0 \le i \le n$.
\end{theorem}

As consequences of Theorem \ref{mainteo2INT}, we provide in Corollaries \ref{re21} and \ref{cor2u3} further finiteness criteria for homological dimensions via Tor modules,  complementing the ones  given in Theorem \ref{cor1}. In the same section, we also provide another duality concerning certain Cohen--Macaulay tensor products; see Proposition \ref{porw}.

In Section 4, we address the consequences of finiteness of homological projective dimensions of the tensor products and their factors. 

Celikbas, Dey and Kobayashi \cite[Theorem 1.4(ii)]{OnTheProjectiveDimensionOfTensorProductsOfModules} proved that if $R$ is a local ring and $M$ and $N$ are non-zero finitely generated $R$-modules such that $\operatorname{pd}_R (M \otimes_R N)<\infty$ and $\Ext_R^i(M,R)=0$ for all $1 \leq i \leq \operatorname{Rfd}_R (M \otimes_R N)$, then $M$ is free.  
Example \ref{example4.2} shows that the corresponding statements for Gorenstein dimension and complete intersection dimension, with the condition of totally reflexive and complete intersection dimension zero instead of freeness fail in general. However, by requiring that certain factor has finite projective dimension and possibly imposing vanishing conditions on more Ext modules, we obtain results close to these analogous.
 
\begin{theorem}[See Theorem \ref{apd66} and Corollary \ref{apd66cor}]  \label{apd66INT}  Let $\operatorname{H-dim}\in \{\operatorname{G-dim, CI-dim}\}$.
        Let $R$ be a Noetherian local ring and let $M$ and $N$ be non-zero finitely generated $R$-modules. Assume that $\operatorname{H-dim}_R (M \otimes_R N)<\infty$ and $\operatorname{pd}_R N<\infty$. Assume in addition that $\Ext_R^i(M,R)=0$ for all $1\leq i \leq \max\{\operatorname{H-dim}_R (M \otimes_R N), \operatorname{pd}_R N\}$. Then $\operatorname{H-dim}M=0$ and $\operatorname{H-dim}_R (M \otimes_R N)=\operatorname{pd}_R N$. 
\end{theorem}

We also obtain the following result when a tensor product has finite Gorenstein dimension and one of its factors is totally reflexive.

\begin{theorem}[See Theorem \ref{totrefExt}] \label{totrefExtINT}
Let $R$ be a Noetherian local ring satisfying $(S_2)$, and let $M,N$ be non-zero finitely generated $R$-modules. Let $n\in\{0,1\}$. Then $M$ is totally reflexive and $N$ is free if the following conditions hold:
\begin{enumerate}
    \item $N$ is totally reflexive and locally free in codimension one.
    \item $M\otimes_RN$ satisfies $(S_n)$ and $\operatorname{G-dim}_R(M\otimes_RN)<\infty$.
    \item $\Ext_R^i(M\otimes_RN,N)=0$ for every $1\leq i\leq \dim R-n$.
\end{enumerate}
\end{theorem}

In Section 5, we address the study of finiteness of homological injective dimension of tensor product and one of the factors. On one hand, as applications of Theorem \ref{mainteo2INT}, we provide an injective version of Theorem \ref{apd66INT}, see Theorem \ref{mainID}. On the other hand we prove:
\begin{theorem}[See Theorem \ref{refif}] \label{refifINT}
Let $R$ be a Cohen--Macaulay local ring of dimension $d$, and let $M$ and $N$ be non-zero finitely generated $R$-modules. Assume that  $\operatorname{id}_R (M \otimes_R N)<\infty$ and that $\operatorname{Gid}_R N<\infty$. If $H_{\mathfrak{m}}^i(N)=0$ for all $\depth_R (M \otimes_R N) \leq i \leq d-1$, then $\operatorname{pd}_R M<\infty$ and $N$ is a Gorenstein module.
\end{theorem}

An application of Foxby equivalence over a Cohen--Macaulay local ring $R$ with canonical module  $\omega$ (see \cite[Theorem 3.4.11]{Christensen}) gives the fact that if $M$ is a finitely generated $R$-module and $N$ is a maximal Cohen--Macaulay $R$-module of finite injective dimension such that $\operatorname{id}_R (M \otimes_R N)<\infty$, then $\operatorname{pd}_R M<\infty$. As a consequence of Theorem \ref{refifINT}, we show  in Corollary \ref{GidofMCM} that this fact remains true if we replace the assumption on $N$ with that of having finite Gorenstein injective dimension.

In Section 6, we address the case where the tensor product has finite complete intersection dimension under the vanishing of finitely many Tor modules. Motivated by \cite[Theorem 1.4(i)]{OnTheProjectiveDimensionOfTensorProductsOfModules}, we obtain the following result:
\begin{theorem}[{See Corollary \ref{recp}}] \label{recpINT}Let $R$ be a Noetherian local ring and let $M$ and $N$ be non-zero finitely generated $R$-modules. Assume that $\operatorname{CI-dim}_R(M \otimes_R N)<\infty$ and $\Tor_i^R(M,N)=0$ for all $1\leq i \leq \operatorname{CI-dim}_R( M\otimes_R N)+2 \operatorname{cx}_R(M\otimes_R N)$. 
Then the following hold:
\begin{enumerate}[(1)]
        \item $\Tor_i^R(M,N)=0$ for any $i>0$.
        \item $\operatorname{CI-dim}_R M + \operatorname{CI-dim}_R N = \operatorname{CI-dim}_R(M \otimes_R N)$.
        \item $\operatorname{cx}_R M+\operatorname{cx}_R N=\operatorname{cx}_R(M\otimes_R N)$.
\end{enumerate}
\end{theorem}
Note that Theorem \ref{recpINT} is actually stronger than \cite[Theorem 1.4(i)]{OnTheProjectiveDimensionOfTensorProductsOfModules} as any finitely generated module $M$ over a  local ring $R$ has complexity zero if and only if $M$ has finite projective dimension.

Finally, Section 7 is for examples concerning Tor modules with finite homological dimension.

\subsection{Background and terminology} \label{setup}Throughout this paper, $R$ denotes a Noetherian commutative ring.  We adopt the notation and terminology concerning derived category and homological dimensions of \cite{DerivedCategoryMethodsInCommutativeAlgebra}. For background and terminology about complete intersection dimensions for complexes we refer the reader to \cite{CompleteIntersectionDimensionsForComplexes,CompleteIntersectionDimensionsandFoxbyClasses,CompleteIntersectionAndQuasi-homologicalDimensions}. For convenience, we record the definitions of complete intersection dimensions here.  For a local ring $R$, we remember that a \emph{quasi-deformation} of $R$ is a diagram of local ring homomorphisms  $R \longrightarrow R' \longleftarrow Q$, where $R'$ is a flat $R$-module, and the second map is surjective and its kernel is generated by a $Q$-regular sequence.
\begin{definition}
    Let $R$ be local, and let $M$ be a complex in $\sD(R)$. Then the \emph{complete intersection dimension}, the \emph{complete intersection injective dimension}, and the \emph{upper complete intersection injective dimension} are given by the following formulas:
 {\small 
    \begin{align*}
        \cdim_R M&:=\inf \{ \pd_Q(R' \ldt_R M)-\pd_Q R' \, | \,  R \rightarrow R' \leftarrow Q \mbox{ is a quasi-deformation}\},\\
        \Cid_R M&:=\inf \{ \id_Q(R' \ldt_R M)-\pd_Q R'\, | \,  R \rightarrow R' \leftarrow Q \mbox{ is a quasi-deformation}\}.\\
       \begin{split}
        \uCid_R M & := \inf \{ \id_Q(R' \ldt_R M)-\pd_Q R' \, | \,  R \rightarrow R' \leftarrow Q \text{ is a quasi-deformation} \\ & \hspace{1.3cm}\text{with $R'$ having Gorenstein formal fibers and $R'/\mathfrak{m} R'$ Gorenstein} \}.
\end{split}
         \end{align*}}
\end{definition}
Recently, the equality $\operatorname{CI-id}_R M=\operatorname{CI*-id}_R M$ was proved for complexes $M \in \Dbf(R)$ in \cite[Corollary 5.5]{CompleteIntersectionAndQuasi-homologicalDimensions}. We frequently use this result without further reference. As mentioned before, the notation $\operatorname{H-dim}$ stands for $\operatorname{pd}$, $\operatorname{Gpd}$ and $\operatorname{CI-dim}$ and $\operatorname{Hid}$ for their respective counterparts. When dealing with finitely generated modules, we write
$\operatorname{G-dim}$ in place of $\operatorname{Gpd}$.

\section{Finite homological dimension of derived tensor product}

In this section, we record and study some implications of  derived tensor product having finite homological dimension, especially when one of the factors has finite homological dimension. Our main contributions concern the finiteness of homological injective dimensions of derived tensor product when one of its factors has also finite homological injective dimension.  More specifically, in this line, we establish an isomorphism and derive several consequences.  In the final part of this section, as applications  of the results reviewed and obtained, we derive some consequences concerning the finiteness of homological dimensions of Tor modules.

For the convenience of the reader and future reference,  we start collecting in the following remark some known results concerning derived tensor product with finite homological dimension mainly when one of its factors has finite projective dimension. 

\begin{remark}\label{revision}  Let $R$ be a local ring, and let  $M$ and $N$ be non-acyclic complexes in $\Dbf(R)$.  It can be deduced from \cite[Theorem 4.2(a)]{IsomorphismsBetweenComplexesWithApplicationsTtheHomologicalTheoryOfModules} that
$$\operatorname{pd}_R (M \ldt_R N)=\operatorname{pd}_R M+\operatorname{pd}_R N.$$ In addition, if $M$ has finite projective dimension, then the following holds:
\begin{enumerate}
 \item (\cite[Theorem 4.2(b)]{IsomorphismsBetweenComplexesWithApplicationsTtheHomologicalTheoryOfModules})  $\operatorname{id}_R(M \ldt_R N)<\infty$ if and only if  $\operatorname{id}_R N<\infty$.
\item  (\cite[Theorem 5.1]{GdimensionOverLocalHomomorphisms})   $\operatorname{Gpd}_R (M\ldt_R N)<\infty$ if and only if  $\operatorname{Gpd}_R N<\infty$. 
\item (\cite[Theorem 3.11]{CompleteIntersectionDimensionsForComplexes})  $\operatorname{CI-dim}_R (M\ldt_R N)<\infty$ if and only if  $\operatorname{CI-dim}_R N<\infty$. 
  \item (\cite[Proposition 4.1(iv)]{AscentPropertiesOfAuslanderCategories} and \cite[Proposition 4.1(b)]{CompleteIntersectionDimensionsandFoxbyClasses})   If $R$ has a dualizing complex, then  $\operatorname{Gid}_R(M \ldt_R N)<\infty$ if and only if  $\operatorname{Gid}_R N<\infty$.
\end{enumerate}
Recently, Christensen and Soto Levins \cite{HomologicalDimensionsOfDerivedHomComplexes} removed boundedness assumption on the homology of $N$ for items (2) and (3).  
\end{remark}
In the following proposition we address the case where a derived tensor product has finite complete intersection dimension without extra assumption that one of its factors has finite projective dimension.

\begin{proposition}\label{CI-dimltensor}
     Let $R$ be a local ring, and let  $M$ and $N$ be non-acyclic complexes in $\Dbf(R)$.  If $\operatorname{CI-dim}_R (M\ldt_R N)<\infty$, then $\operatorname{CI-dim}_R (M \oplus N)<\infty$. If in addition $M \ldt_R N \in \Db(R)$, then
     $$\operatorname{CI-dim}_R (M\ldt_R N)=\operatorname{CI-dim}_R M+ \operatorname{CI-dim}_R N.$$
     \end{proposition}
     \begin{proof} Assume that $\operatorname{CI-dim}_R (M\ldt_R N)<\infty$.  There is a  quasi-deformation $R \rightarrow R^\prime \leftarrow Q$ such that $\operatorname{pd}_Q( (M \ldt_R N) \otimes_R R^\prime)<\infty$. By  \cite[Lemma 4.2]{OnTheDepthOfTensorProductsOverCohenMacaulayRings}, $\operatorname{pd}_Q( (M \otimes_R R^\prime) \ldt_Q (N \otimes_R R^\prime))<\infty$. Thus, by \cite[Lemma 6.2.5]{HyperhomologicalAlgebra}, $\operatorname{pd}_Q(M \otimes_R R^\prime)<\infty$ and $\operatorname{pd}_Q (N \otimes_R R^\prime)<\infty$. Thus, $\operatorname{CI-dim}_R (M \oplus N)<\infty$.

      Since $M$ and $N$ have finite complete intersection dimension,  by the derived depth formula for complete intersection dimension (see \cite[Theorem 4.4]{VanishingOfTateHomologyAndDepthFormulasOverLocalRings}), we have that
 $$\depth_R (M \ldt_R N)=\depth_R M+\depth_R N-\depth R$$

     Given that $M \ldt_R N$, $M$ and $N$ have finite complete intersection dimension, by
     \cite[Proposition 3.3]{CompleteIntersectionDimensionsForComplexes}, the following equalities hold:
\begin{align*}
    \operatorname{CI-dim}_R (M \ldt_R N)&=\depth R-\depth_R (M\ldt_R N)\\
    \operatorname{CI-dim}_R M&=\depth R -\depth_R M \\
    \operatorname{CI-dim}_R N&=\depth R -\depth_R N.
\end{align*}
Combining these three equalities with the preceding equality, we obtain the required equality.
\end{proof}

The following is a version of Remark \ref{revision}(4) for complete intersection injective dimension.

\begin{proposition} \label{esqf1z}Let $R$ be a local ring,  and let $M$ and $N$ be non-acyclic complexes in $\Dbf(R)$. Assume that $\operatorname{pd}_R M<\infty$. Then  $\operatorname{CI-id}_R(M \ldt_R N)<\infty$ if and only if  $\operatorname{CI-id}_R N<\infty$. 
    \end{proposition}
    \begin{proof} The ``if'' part follows from \cite[Proposition 4.4]{CompleteIntersectionDimensionsandFoxbyClasses}. Now, to prove the remaining implication, we may assume that $R$ is complete in view of \cite[Corollary 3.7]{CompleteIntersectionDimensionsandFoxbyClasses}, and therefore $R$ has a dualizing complex $D$. Applying \cite[Corollary 8.4.13(b)]{DerivedCategoryMethodsInCommutativeAlgebra}, we have that 
 $$\RHom_R(D, M \ldt_R N) \simeq \RHom_R(D, N \ldt_R M)\simeq \RHom_R(D, N)\ldt_R M.$$
   Hence an application of \cite[Theorem E]{CompleteIntersectionDimensionsandFoxbyClasses} gives that $\operatorname{CI-dim}_R (\RHom_R(D, M \ldt_R N))<\infty$. Thus the result follows from Remark \ref{revision}(3).
  \end{proof}

Now, we study and review results concerning the finiteness of homological injective dimensions of derived tensor product and of one of its factors. The remark below records some results in this direction, and for revision of the terminology that is used there we refer the reader to \cite[Definition 10.3.3]{DerivedCategoryMethodsInCommutativeAlgebra}.

\begin{remark} \label{reaas}Let $R$ be a local ring, and  let $M$ and $N$ be non-acyclic complexes in $\Dbf(R)$. In \cite[Theorem 3.6]{HomologicalDimensionsOfDerivedHomComplexes} it is proved that if $\operatorname{id}_R (M \ldt_R N)<\infty$ and $\operatorname{id}_R N<\infty$, then $\operatorname{pd}_R M<\infty$. From their proof and \cite[Proposition 4.1(a)]{CompleteIntersectionDimensionsandFoxbyClasses}, it can be noticed that: If $R$ has a dualizing complex,  $M \ldt_R N \in \widehat{\mathcal{B}}(R)$ and $\operatorname{id}_R N<\infty$, then $M \ldt_R N$ is homologically bounded and $M \in \mathcal{A}(R)$. Thus, passing to completion, one can conclude particularly that: If $R$ is local, $\operatorname{Gid}_R (M \ldt_R N)<\infty$ and $\operatorname{id}_R N<\infty$, then $\operatorname{Gpd}_R M <\infty$
\end{remark}

Our main result in this section is stated below and in particular provides an isomorphism under the assumption that derived tensor product and one of its factors have both finite Gorenstein injective dimension. Recall from \cite[Theorem 19.1.13]{DerivedCategoryMethodsInCommutativeAlgebra} that if $R$ has a dualizing complex $D$, then $\widehat{\mathcal{B}}(R)$ contains all complexes with finite Gorenstein injective dimension. 

\begin{theorem}\label{isot} 
Let $R$ be a ring with dualizing complex $D$, let $M$ and $N$ be complexes in $\sD(R)$, and let $L$ be a complex in $\Dbf(R)$.
If $M \ldt_R N$ and $N$ are in $\hat{\mathcal{B}}(R)$ (e.g., if they have finite Gorenstein injective dimension), and $\operatorname{id}_R L<\infty$, then the tensor evaluation map
$$M \ldt_R \RHom_R(L, N) \longrightarrow \RHom_R(L, M \ldt_R N)$$
is an isomorphism in $\sD(R)$. In particular, $M \ldt_R \RHom_R(L, N) \in \widehat{\mathcal{A}}(R)$.
\end{theorem}
\begin{proof}
    We first prove the case where $L=D$. Let $F$ and $G$ be semi-free resolutions of $D$ and $M$. For a complex $X$, we define the natural homomorphism 
$$
\alpha_X: \Hom_R(F,X)\otimes_R F \to X: \psi \otimes x \mapsto \psi(x).
$$
In particular, $\alpha_{G\otimes_R N}$ and $\alpha_N$ are quasi-isomorphisms as 
 $M \ldt_R N$ and $N$ are in $\widehat{\mathcal{B}}(R)$. 

Consider the tensor-Hom adjunction morphism
\begin{align*}
\Hom_R(G\otimes_R \Hom_R(F,N)\otimes_R F, G\otimes_R N) &\to \Hom_R(G\otimes_R \Hom_R(F,N), \Hom_R(F, G\otimes_R N)),\\
\Phi &\mapsto [g\otimes \psi \mapsto [h \mapsto \Phi(g\otimes\psi\otimes h)]].
\end{align*}
Let $\beta: G\otimes_R \Hom_R(F,N)\to \Hom_R(F, G\otimes_R N)$ denote the homomorphism corresponding to $G\otimes\alpha_N$, which is the tensor evaluation map.
For homogeneous elements $g\in G$, $\psi\in \Hom_R(F,N)$, and $f\in F$, one has $\beta(g\otimes \psi)=[h \mapsto g\otimes \psi(h)]$ as an element of $\Hom_R(F, G\otimes_R N)$, and hence we have
$$
\bigl(\alpha_{G\otimes_R N} \circ (\beta\otimes F)\bigr)(g\otimes \psi\otimes f)
=g\otimes \psi (f)=(G\otimes \alpha_N)(g\otimes \psi\otimes f).
$$
We obtain $\alpha_{G\otimes_R N} \circ (\beta\otimes F)=G\otimes \alpha_N$. 
Since $\alpha_{G\otimes_R N}$ and $G\otimes \alpha_N$ are quasi-isomorphisms, so is $\beta\otimes F$.
This is equivalent to saying that $C\otimes_R F\cong C\ldt_R D$ is acyclic where $C$ is the mapping cone of $\beta$. 
It follows from \cite[Theorems 15.1.15, 15.1.16, and Proposition 18.2.8]{DerivedCategoryMethodsInCommutativeAlgebra} that
$$
\emptyset=\supp_R(C\ldt_R D)=\supp_R C\cap\supp_R D=\supp_R C\cap\Spec R=\supp_R C.
$$
Again, by \cite[Theorem 15.1.15]{DerivedCategoryMethodsInCommutativeAlgebra}, we see that $C$ is acyclic; that is, $\beta$ is a quasi-isomorphism.

The tensor evaluation map gives rise to a natural transformation between $M \ldt_R \RHom_R(-, N)$ and $\RHom_R(-, M \ldt_R N)$. In particular, if two of the three components of the natural transformation associated with an exact triangle are quasi-isomorphisms, then so is the third.
If $\operatorname{id}_R L<\infty$, then $\operatorname{pd}_R \RHom_R(L,D)<\infty$.
Thus, $\RHom_R(L,D)$ can be built from finitely generated free modules by finitely many direct summands, cones, and shifts. Taking the $D$-duals of the corresponding exact triangles, we see that $L$ can be built from $D$ by finitely many direct sums, summands, cones and shifts. Hence, the tensor evaluation map is a quasi-isomorphism and $M \ldt_R \RHom_R(L, N) \in \widehat{\mathcal{A}}(R)$.
\end{proof}

\begin{corollary} Let $R$ be a local ring, let $M$, $N$ and $L$ be complexes in $\Df(R)$ such that $M \ldt_R N$, $N$ and $L$ are in $\Dlb(R)$.  If $M \ldt_R N$ and $N$ have finite Gorenstein injective dimension, and $L$ has finite injective dimension,  then the tensor evaluation map
$$M \ldt_R \RHom_R(L, N) \longrightarrow \RHom_R(L, M \ldt_R N)$$
is an isomorphism in $\sD(R)$. 
\end{corollary}
\begin{proof} Let $F$ and $G$ be semi-free resolution of $L$ and $M$, respectively, and consider the tensor evaluation map $\varphi: G \otimes_R \Hom_R(F, N) \to \Hom_R(F, G \otimes_R N)$. It suffices to show that $C:=\operatorname{Cone}(\varphi)$ is acyclic.

We have canonical morphisms in $\sD(R)$, $$(M \ldt_R \RHom_R(L, N) ) \otimes_R \widehat{R}\to  (M \otimes_R \widehat{R}) \ldt_{\widehat{R}} \RHom_{\widehat{R}}(L \otimes_R \widehat{R}, N \otimes_R \widehat{R}) \text{ and }$$
$$\RHom_R(L, M \ldt_R N) \otimes_R \widehat{R}\to \RHom_{\widehat{R}}(L \otimes_R \widehat{R}, (M \otimes_R \widehat{R}) \ldt_{\widehat{R}} (N \otimes_R \widehat{R})),$$
which are isomorphisms in $\sD(R)$; see  \cite[Propositions 12.3.29 and 12.3.31]{DerivedCategoryMethodsInCommutativeAlgebra}. Thus, we have a commutative diagram,
\[
\begin{tikzcd}[column sep=large, row sep=large]
(G\otimes_R\Hom_R(F,N))\otimes_R \widehat{R}
\arrow[r, "\varphi\otimes_R \widehat{R}"]
\arrow[d, "\beta"']
&
\Hom_R(F,G\otimes_R N)\otimes_R \widehat{R}
\arrow[d, "\gamma"]
\\
(G\otimes_R \widehat{R})\otimes_{\widehat{R}}\Hom_{\widehat{R}}(F\otimes_R \widehat{R},N\otimes_R \widehat{R})
\arrow[r, "\psi"']
&
\Hom_{\widehat{R}}(F\otimes_R \widehat{R},(G\otimes_R \widehat{R})\otimes_{\widehat{R}}(N\otimes_R \widehat{R})),
\end{tikzcd}
\]
where the vertical maps are quasi-isomorphisms and the morphism $\psi$ is a tensor evaluation map. This induces a quasi-isomorphism $\operatorname{Cone}(\varphi_{\widehat{R}})\simeq C \otimes_R \widehat{R}$. This together with \cite[Theorem 19.2.34 and Proposition 17.3.25]{DerivedCategoryMethodsInCommutativeAlgebra} show hence that passing to the completion, we may assume that $R$ is a complete local ring. Now the result follows from Theorem \ref{isot}.
\end{proof}

Next, we explore some consequences of Theorem \ref{isot}.

\begin{corollary}\label{seff1}
    Let $R$ be a local ring, and let $M$ and $N$ be non-acyclic complexes in $\Dbf(R)$ such that  $M \ldt_R N$ is in $\Db(R)$. Assume that $\operatorname{Gid}_R N<\infty$. 
    \begin{enumerate}
        \item If $\operatorname{id}_R( M \ldt_R N)<\infty$, then $\operatorname{pd}_R M<\infty$ and $\operatorname{id}_R N<\infty$.
    \item If $\operatorname{CI-id}_R( M \ldt_R N)<\infty$, then $\operatorname{CI-dim}_R M<\infty$ and $\operatorname{CI-id} N<\infty$. 
    \end{enumerate}
\end{corollary}
\begin{proof} In view of \cite[Proposition 18.3.10]{DerivedCategoryMethodsInCommutativeAlgebra} and \cite[Theorem5.3(1)]{CompleteIntersectionAndQuasi-homologicalDimensions}, for proving both items, we may assume that $R$ has a dualizing complex $D$. Under the assumptions of (1) and (2),  $M \ldt_R N$ is in $\widehat{\mathcal{B}}(R)$ by \cite[Theorem 10.3.7]{DerivedCategoryMethodsInCommutativeAlgebra} and \cite[Theorem 5.2]{CompleteIntersectionDimensionsandFoxbyClasses}. Consequently, Theorem \ref{isot} yields
    $$M \ldt_R \RHom_R(D,N) \simeq \RHom_R(D, M \ldt_R N).$$

If $\operatorname{id}_R (M\ldt_R N)<\infty$, then it follows from \cite[Theorem 19.1.1]{DerivedCategoryMethodsInCommutativeAlgebra} that $\operatorname{pd}_R (M \ldt_R \RHom_R(D,N))<\infty$ and $\RHom_R(D,N) \in \Dbf(R)$. Thus, \cite[Proposition 16.4.6]{DerivedCategoryMethodsInCommutativeAlgebra} yields $\operatorname{pd}_R M<\infty$ and $\operatorname{pd} (\RHom_R(D,N))<\infty$. Applying again \cite[Theorem 19.1.1]{DerivedCategoryMethodsInCommutativeAlgebra}, we obtain $\operatorname{id}_R N<\infty$. This proves (1).

If $\operatorname{CI-id}_R (M\ldt_R N)<\infty$, then  $\operatorname{CI-dim}_R (M \ldt_R \RHom_R(D,N))<\infty$ from \cite[Theorem E]{CompleteIntersectionDimensionsandFoxbyClasses}. Thus, by Proposition \ref{CI-dimltensor}, $\operatorname{CI-dim}_R M<\infty$ and $\operatorname{CI-dim}_R (\RHom_R(D,N))<\infty$. Again by \cite[Theorem E]{CompleteIntersectionDimensionsandFoxbyClasses}, $\operatorname{CI-id}_R N<\infty.$ This proves (2).
\end{proof}

With an approach consisting of applying Theorem \ref{isot}, we give an alternative proof of the result mentioned in Remark \ref{reaas} concerning derived tensor product of finite Gorenstein injective dimension and subsequently provide a variation of that result. 

\begin{corollary}\label{cor2edx} Let $R$ be a local ring, and let $M$ and $N$ be non-acyclic complexes in $\Dbf(R)$. If $\operatorname{Gid}_R( M \ldt_R N)<\infty$ and $\operatorname{id}_R N<\infty$, then $\operatorname{Gpd}_R M<\infty$. 
\end{corollary}
\begin{proof} 

    In view of \cite[Theorems 19.2.34 and 19.4.22]{DerivedCategoryMethodsInCommutativeAlgebra}, we may assume that $R$ is complete and therefore $R$ admits a dualizing complex $D$. As $M \ldt_R N$ and $N$ have both finite Gorenstein injective dimension, then they are in $\widehat{\mathcal{B}}(R)$ by \cite[Theorem 19.1.13]{DerivedCategoryMethodsInCommutativeAlgebra}. Consequently, by Theorem \ref{isot}, we obtain an isomorphism
  $$M \ldt_R \RHom_R(D,N) \simeq \RHom_R(D, M \ldt_R N).$$

   Since $M \ldt_R N$ has finite Gorenstein injective dimension, then $\RHom_R(D, M \ldt_R N)$ is homologically bounded to the right and is in $\widehat{\mathcal{A}}(R)$; see \cite[Proposition 19.1.2(b) and Theorem 19.1.13]{DerivedCategoryMethodsInCommutativeAlgebra}. On the other hand, as $N$ has finite injective dimension, then   $\RHom_R(D,N)$ has finite projective dimension by \cite[Theorem 19.1.1]{DerivedCategoryMethodsInCommutativeAlgebra} and hence $M \ldt_R \RHom_R(D,N)$ is homologically bounded. Taking all these considerations into account, the above isomorphism shows that $M \ldt_R \RHom_R(D,N)$ is in $\Dbf(R)$ and in  $\widehat{\mathcal{A}}(R)$. Therefore, by \cite[Theorem 1.2]{HomologicalDimensionsOfDerivedHomComplexes}, $\operatorname{Gpd}_R (M \ldt_R \RHom_R(D,N))<\infty$, and then the desired conclusion follows from an application of \cite[Proposition 2.3]{HomologicalDimensionsOfDerivedHomComplexes}.
\end{proof}

Unlike  Corollary \ref{cor2edx},  the following corollary assumes that the derived tensor product has bounded homology but removes the  boundedness assumption on the homology of one of its factors.

\begin{corollary}\label{eswx}  Let $R$ be a local ring, and let $M$ be a non-acyclic complex in $\Df(R)$  and $N$ be a non-acyclic complex in $\Dbf(R)$ such that $M \ldt_R N \in \Db(R)$. If $\operatorname{Gid}_R( M \ldt_R N)<\infty$ and $\operatorname{id}_R N<\infty$, then $M$ is in $\Dbf(R)$ and   $\operatorname{Gpd}_R M
<\infty$.
\end{corollary}
\begin{proof}
     In view of \cite[Theorems 19.2.34 and 19.4.22]{DerivedCategoryMethodsInCommutativeAlgebra} and the faithfully flatness of $R \to \widehat{R}$, we may assume that $R$ is complete and therefore $R$ admits a dualizing complex $D$. As $M \ldt_R N$ and $N$ have both finite Gorenstein injective dimension, they are in $\widehat{\mathcal{B}}(R)$ by \cite[Theorem 19.1.13]{DerivedCategoryMethodsInCommutativeAlgebra}. Consequently, Theorem \ref{isot} yields
    $$M \ldt_R \RHom_R(D,N) \simeq \RHom_R(D, M \ldt_R N).$$
    Foxby-Sharp equivalence (\cite[Theorem 19.1.1]{DerivedCategoryMethodsInCommutativeAlgebra}) shows $M \ldt_R \RHom_R(D,N)$ is homologically bounded of finite Gorenstein projective dimension and $\RHom_R(D,N)$ has finite projective dimension. Moreover, by \cite[Theorem 18.5.10]{DerivedCategoryMethodsInCommutativeAlgebra}, $M$ is homologically bounded. In addition, by \cite[Theorem 5.1]{GdimensionOverLocalHomomorphisms}, $\operatorname{Gpd}_R M<\infty$. 
\end{proof}

\begin{corollary}\label{2341m} Let $R$ be a local ring, and let $M$ be a complex in $\Df(R)$  and $N$ be a non-acyclic complex in $\Dbf(R)$ such that $M \ldt_R N \in \Db(R)$. In addition, assume that  $\operatorname{id}_R N<\infty$.
\begin{enumerate}
    \item If $\operatorname{id}_R( M \ldt_R N)<\infty$, then $M \in \Db(R)$ and  $\operatorname{pd}_R M<\infty$.
    \item If $\operatorname{CI-id}_R( M \ldt_R N)<\infty$, then $M \in \Db(R)$ and  $\operatorname{CI-dim}_R M<\infty$.
\end{enumerate}
\end{corollary}
\begin{proof} In view of  \cite[Remark 2.5]{CompleteIntersectionDimensionsandFoxbyClasses}, \cite[Theorem 5.3]{CompleteIntersectionAndQuasi-homologicalDimensions}, and the faithfully flatness of $R \to \widehat{R}$, we may assume for item (2) that $R$ has a dualizing complex. Either in item (1), or (2) with the extra assumption that $R$ has dualizing complex, we have that $M \ldt_R N$ has finite Gorenstein injective dimension; see \cite[Theorem 10.3.7]{DerivedCategoryMethodsInCommutativeAlgebra} and \cite[Theorem 5.2(b)]{CompleteIntersectionDimensionsandFoxbyClasses}. Now an application of Corollary \ref{eswx} shows that $M \in \Db(R)$. Then the result follows from Corollary \ref{seff1}.
\end{proof}

As an application of results collected and obtained, we derive results concerning the finiteness of homological dimensions of Tor modules.

\begin{theorem}\label{cor1} Let $R$ be a local ring, and let $M$ and $N$ be non-zero finitely generated $R$-modules.   Then:
\begin{enumerate}
    \item Assume that $\Tor_i^R(M,N)=0$ for all $i\gg 0$.
    \begin{enumerate}
        \item If $\operatorname{pd}_R \Tor_i^R(M,N)<\infty$ for all $i$, then $\operatorname{pd}_R M<\infty$ and $\operatorname{pd}_R N<\infty$.
        \item If $\operatorname{CI-dim}_R (\bigoplus_{i} \Tor_i^R(M,N))<\infty$, then $\operatorname{CI-dim}_R M<\infty$ and $\operatorname{CI-dim}_R N<\infty$.
    \end{enumerate}
    \item Assume that $\operatorname{pd}_R M<\infty$ and set $s= \min\{\operatorname{Rfd}_R M, \operatorname{Rfd}_R N\}$. 
    \begin{enumerate} 
     \item If $\operatorname{id}_R \Tor_i^R(M,N)<\infty$ for all $0 \leq i \leq s$, then $\operatorname{id}_R N<\infty$. 
        \item If $\operatorname{G-dim}_R \Tor_i^R(M,N)<\infty$ for all $0 \leq i \leq s$, then $\operatorname{G-dim}_R N<\infty$. 
        \item  If $R$ has a dualizing complex and $\operatorname{Gid}_R \Tor_i^R(M,N)<\infty$ for all $0 \leq i \leq s$, then $\operatorname{Gid}_R N<\infty$. 
        \item If $\operatorname{CI-id}_R (\bigoplus_{i=0}^s \Tor_i^R(M,N))<\infty$, then $\operatorname{CI-id}_R N<\infty$. 
    \end{enumerate}
    \item Assume that $\operatorname{Gid}_R N<\infty$ and $\Tor_i^R(M,N)=0$ for all $i \gg 0$.
    \begin{enumerate}
 \item If $\operatorname{id}_R  \Tor_i^R(M,N)<\infty$ for all $i$, then $\operatorname{pd}_R M<\infty$ and $\operatorname{id}_R N<\infty$.
    \item If $\operatorname{CI-id}_R(\bigoplus_{i} \Tor_i^R(M,N))<\infty$, then $\operatorname{CI-dim}_R M<\infty$ and $\operatorname{CI-id}N<\infty$.
    \end{enumerate}
\end{enumerate}
\end{theorem}
\begin{proof}
In each one of the three items, $M \ldt_R N$ is homologically bounded. In fact, this is an assumption for items (1) and (3); while for item (2) this holds since $\operatorname{pd}_R M<\infty$ in that case. Moreover,  in that item, $\operatorname{Rfd}_R M=\operatorname{pd}_R M$ and  $\Tor_i^R(M,N)=0$ for all $i> \min \{ \operatorname{Rfd}_R M, \operatorname{Rfd}_R N\}$.

Now, if $\mathcal{H}$ denotes any of the homological dimensions pd, id, G-dim, Gid, CI-dim and CI-id, and $X$ is a complex in $\Dbf(R)$ such that $\mathcal{H}(\bigoplus_i \operatorname{H}_i(X))<\infty$, then $\mathcal{H}(X)<\infty$; see \cite[Lemma 2.1]{OnExtensionModulesOfFiniteHomologicalDimension}, \cite[Lemma 4.1]{NumericalApectsofComplexesOfFiniteHomologicalDimensions}, \cite[Lemma 2.5]{FinitennesofHomologicaldimensionsofRHomcomplexes} and \cite[Proposition 4.6]{GLevelsOfPerfectComplexesAndABassFormulaForLevels}. Hence, in each subitem, the finiteness of the homological dimension in question for the Tor modules $\operatorname{Tor}_i^R(M,N)$ (or for their direct sum in the case of complete intersection homological dimensions) implies the finiteness of the corresponding homological dimension of $M \ldt_R N$.

With this in mind: Subitems (1.a) and (1.b) follow from the first equality in Remark \ref{revision} and Proposition \ref{CI-dimltensor}, respectively. Subitems (2.a), (2.b) and (2.c) follow from  items (1), (2) and (4) of Remark \ref{revision}, respectively,  where (2.d) follows from Proposition \ref{esqf1z}. Finally, subitems (3.a) and (3.b) follow from  Corollary \ref{seff1}.

\end{proof}

Particularly, we can derive the following corollary which should be compared with \cite[Corollary 4.4]{NumericalApectsofComplexesOfFiniteHomologicalDimensions}.

\begin{corollary}\label{cor2} Assume that $R$ is local, and let $M$ be a non-zero finitely generated $R$-module such that $\operatorname{pd}_R M < \infty$ and $\operatorname{Gid}_R \operatorname{Tor}_i^R(M,M) < \infty$ for all $0 \leq i \leq \depth R - \depth_R M$. Then $R$ is Gorenstein. 
\end{corollary}

\begin{proof} We may assume that $R$ is complete. Then $R$ admits a dualizing complex. By Theorem \ref{cor1}(2.c), one has $\operatorname{Gid}_R M< \infty$. The result now follows from \cite[Theorem 6.3.2]{Christensen}. 
\end{proof}

In the proof of Theorem \ref{cor1}, we used the fact that if  $M$ and $N$ are $R$-modules such that $\operatorname{Gid}_R \Tor_i^R(M,N)<\infty$ for all $i$ and $\Tor_i^R(M,N)=0$ for all $i \gg 0$, then $\operatorname{Gid}_R (M \ldt_R N)<\infty$; which is a consequence of \cite[Proposition 4.6]{GLevelsOfPerfectComplexesAndABassFormulaForLevels}. 
We finish this section by showing that in general this holds when $R$ has finite Krull dimension  without assuming that the modules $\Tor_i^R(M,N)$ eventually vanish. 

 \begin{proposition} Let $R$ be a ring with finite Krull dimension and let $X$ be a complex in $\Drb(R)$. If $\operatorname{Gid}_R \operatorname{H}_i(X)<\infty$ for all $i$, then $\operatorname{Gid}_R X<\infty$. In particular, if $M$ and $N$ are $R$-modules such that $\operatorname{Gid}_R \Tor_i^R(M,N)<\infty$ for all $i$, then $\operatorname{Gid}_R (M \ldt_R N)<\infty$.
\end{proposition}
\begin{proof}
Without loss of generality, we may assume that $X_i=0$ for all $i<0$. The sequence of natural surjections \{$X_{\subset n} \twoheadrightarrow X_{\subset {n-1}}\}_{n \geq 0}$ is a tower and determines a $\mathbb{Z}$-inverse system whose limit is $X$. For each $n\geq 0$, all the homologies of complex $X_{\subset n}$  have finite Gorenstein injective dimension by \cite[Proposition 4.6]{GLevelsOfPerfectComplexesAndABassFormulaForLevels}, so $\operatorname{Gid}_R X_{\subset n}<\infty$. Moreover, by \cite[Proposition 9.4.1]{DerivedCategoryMethodsInCommutativeAlgebra}, $$\operatorname{Gid}_RX_{\subset n}\leq \operatorname{FID}(R)-\inf X_{\subset n}\leq \operatorname{FID}(R).$$
Hence, by \cite[Proposition 9.2.22]{DerivedCategoryMethodsInCommutativeAlgebra}, $\operatorname{Gid}_R(\prod_{n \in \mathbb{N}} X_{\subset n})<\infty.$ Now, by \cite[Lemma 3.5.14]{DerivedCategoryMethodsInCommutativeAlgebra},  we have a short exact sequence 

$$0 \longrightarrow X \longrightarrow
\prod_{n \in \mathbb{N}} X_{\subset n}
\longrightarrow
\prod_{n \in \mathbb{N}} X_{\subset n}
\longrightarrow 0.$$
Hence, by the two-out-of-three property for Gorenstein injective dimension (see \cite[Proposition 9.2.15]{DerivedCategoryMethodsInCommutativeAlgebra}), we have that $\operatorname{Gid}_R X<\infty$.
\end{proof}

\section{Dualities for Tor modules with finite homological dimension}

In this section, we investigate the consequences of the finiteness of the homological dimension of finitely many modules $\operatorname{Tor}_{i}^{R}(M,N)$ with the aim of furnishing a duality between Tor modules of finite homological dimension. Our main result in this section,    
Theorem \ref{mainteo2}, establishes such a duality, and another one is provided for certain tensor products with finite homological dimension in Proposition \ref{porw}. 

Let \(\mathcal X\) be a class of objects in an abelian category. We say that \(\mathcal X\) is \textit{closed under short exact sequences} if, whenever two objects in a short exact sequence belong to \(\mathcal X\), so does the third. We also say that \(\mathcal X\) is \textit{closed under isomorphisms} if every object isomorphic to an object in \(\mathcal X\) also belongs to \(\mathcal X\). These closure properties will be useful in establishing the following result.
For nomenclature on semidualizing modules and their corresponding Auslander classes, we refer to \cite{Sather}.

\begin{lemma}\label{Lemma2} Let $\mathcal{X}$ be a class of $R$-modules closed under short exact sequences and isomorphisms. Let $M$ be a finitely generated $R$-module and $N$ be an $R$-module, and let $n$ be a non-negative integer. Suppose that $\operatorname{Tor}_i^R(M, N)$ and $N$ belong to $\mathcal{X}$ for all $0 \le i \le n$. Then $\Omega^i(M)\otimes_{R} N \in \mathcal{X}$ for all $0 \le i \le n$.
\end{lemma}

\begin{proof} We must show that for all $0 \le j \le n$, we have $\Omega^j(M)\otimes_{R} N \in \mathcal{X}$. We prove this by induction on $j$. For $j = 0$, this holds by hypothesis. Now suppose $0 < j \le n$ and that $\Omega^{j-1}(M)\otimes_{R} N \in \mathcal{X}$. We have an exact sequence
\[
0 \to \Omega^j(M) \to R^{n_{j-1}} \to \Omega^{j-1}(M) \to 0.
\]
This yields the exact sequence
\begin{equation*} 0 \to \operatorname{Tor}_j^R(M, N) \to \Omega^{j}(M)\otimes_{R}N \to N^{n_{j-1}} \to \Omega^{j-1}(M)\otimes_{R}N \to 0, 
\end{equation*}
where $\operatorname{Tor}_1^R(\Omega^{j-1}(M), N) \cong \operatorname{Tor}_j^R(M, N)$. Such an exact sequence can be split into
$$0 \to \operatorname{Tor}_j^R(M, N) \to \Omega^{j}(M)\otimes_{R}N \to K \to 0$$
and
$$0 \to K\to N^{n_{j-1}} \to \Omega^{j-1}(M)\otimes_{R}N \to 0.$$
Since $\mathcal{X}$ is closed under short exact sequences and isomorphisms, it follows from the two exact sequences that $\Omega^{j}(M)\otimes_{R}N\in \mathcal{X}$.
\end{proof}

\begin{theorem}\label{mainteo} Let $C$ be a semidualizing $R$-module, and let $n$ be a non-negative integer. Let $M$ be a finitely generated $R$-module and $N$ be an $R$-module. Assume that  $N \in \mathcal{B}_{C}(R)$ and $\operatorname{Tor}_i^R(M, N) \in \mathcal{B}_{C}(R)$ for all $0 \le i \le n$. Then, for all $0 \le i \le n$, there is a natural isomorphism
$$\operatorname{Tor}_i^R(M, \operatorname{Hom}_{R}(C,N))\cong \operatorname{Hom}_R(C,\operatorname{Tor}_i^R(M,N)).$$
When $i=0$, one such isomorphism is given by the tensor evaluation homomorphism
\[
\Phi_{M,N} \colon M\otimes_{R} \operatorname{Hom}_R(C,N)
\longrightarrow \operatorname{Hom}_R(C, M \otimes_R N),
\qquad
m \otimes \varphi \longmapsto \varphi_m,
\]
where $\varphi_m \colon C \to M \otimes_R N$ is given by
$\varphi_m(c) = m \otimes \varphi(c)$ for all $c \in C$.
\end{theorem}

\begin{proof} We first prove that the tensor evaluation homomorphism $\Phi_{M,N}$  is an isomorphism, which gives the desired result for $i=0$. When $M = R^r$ for some $r \geq 0$, it is clear that $\Phi_{M, N}$ is an isomorphism. For the general case, consider a finite presentation of $M$,
\[
R^s \xrightarrow{\ \partial_1\ } R^r \xrightarrow{\ \partial_0\ } M \to 0 .
\]
Applying $-\otimes_{R}N$ to this sequence, we obtain an exact sequence
\[
N^{s}
\xrightarrow{\ \partial_1^{*}\ }
N^{r}
\xrightarrow{\ \partial_0^{*}\ }
M\otimes_{R} N\to 0,
\]
where all the $R$-modules in the above exact sequence belong to $\mathcal{B}_{C}(R)$ and $\ker(\partial_1^{*})\in \mathcal{B}_{C}(R)$. We obtain the following commutative diagram:
\[
\begin{tikzcd}
 R^{s}\otimes_{R}\operatorname{Hom}_R(C,N)
\arrow[r]
\arrow[d,"\Phi_{R^s,N}"'] &
R^{r}\otimes_{R}\operatorname{Hom}_R(C,N)
\arrow[r]
\arrow[d,"\Phi_{R^r,N}"'] &
M\otimes_{R} \operatorname{Hom}_R(C,N)
\arrow[d,"\Phi_{M,N}"']  \arrow[r] & 0 \\
\operatorname{Hom}_R(C,N^{s}) \arrow[r] &
\operatorname{Hom}_R(C,N^{r})
\arrow[r] &
\operatorname{Hom}_R(C,M\otimes_{R} N)  \arrow[r] & 0.
\end{tikzcd}
\]
Note that the first row is exact by the right exactness of $-\otimes_R \Hom_R(C,N)$, while the second one is exact by \cite[Lemma 3.1.12(b)]{Sather}. Since $\Phi_{R^r,N}$ and $\Phi_{R^s,N}$ are isomorphisms,
it follows from the Five Lemma that $\Phi_{M,N}$ is an isomorphism.

Assume now that $i > 0$, and consider the short exact sequence
\[
0 \to \Omega^i(M) \to R^{n_{i-1}} \to \Omega^{i-1}(M) \to 0 .
\]
Then we obtain the following exact sequence:
$$0 \to \operatorname{Tor}_1^R(\Omega^{i-1}(M), N) \to \Omega^{i}(M)\otimes_{R}N \to N^{n_{i-1}} \to \Omega^{i-1}(M)\otimes_{R}N \to 0.$$
Now, since $\operatorname{Tor}_1^R(\Omega^{i-1}(M), N) \cong \operatorname{Tor}_i^R(M, N)$, it follows by \cite[1.9(a)]{Takahashi-White} and Lemma \ref{Lemma2} that for each $0<i\leq n$, all $R$-modules in this sequence belong to $\mathcal{B}_{C}(R)$.
Such a sequence yields the following commutative diagram:
\[
{\small\begin{tikzcd}
0 \arrow[r] &
\operatorname{Tor}_1^R(\Omega^{i-1}(M), \operatorname{Hom}_{R}(C,N))
\arrow[r]
 &
\Omega^{i}(M)\otimes_{R}\operatorname{Hom}_R(C, N)
\arrow[r]
\arrow[d,"\Phi_{\Omega^{i}(M),N}"'] &
R^{n_{i-1
}}\otimes_R \operatorname{Hom}_R(C,N)
\arrow[d,"\Phi_{R^{n_{i-1}},N}"']\\
0 \arrow[r] &
\operatorname{Hom}_R(C,\operatorname{Tor}_1^R(\Omega^{i-1}(M), N))
\arrow[r] &
\operatorname{Hom}_R(C,\Omega^{i}(M)\otimes_{R}N)
\arrow[r] &
\operatorname{Hom}_R(C, N^{n_{i-1}}),
\end{tikzcd}}
\]
where both rows are exact, the second one by \cite[Lemma~3.1.12]{Sather}.

Moreover, by the previous case ($i=0$), all the vertical maps are isomorphisms.
Therefore, by \cite[Proposition 2.71]{Rotman}, there exists a natural isomorphism
$\operatorname{Tor}_1^R(\Omega^{i-1}(M), \operatorname{Hom}_{R}(C,N))\cong \operatorname{Hom}_R(C,\operatorname{Tor}_1^R(\Omega^{i-1}(M), N))$,
from which the desired result follows.
\end{proof}

The main result of this section is the next theorem, where we provide the following duality for Tor modules with finite homological dimension.
This should be compared with \cite[Theorem 4.6]{OnExtensionModulesOfFiniteHomologicalDimension}.

\begin{theorem}\label{mainteo2} Assume that $R$ is a Cohen--Macaulay local ring with canonical module $\omega$, and let $n$ be a non-negative integer. Let $M$ be a finitely generated $R$-module and let $N$ be an $R$-module such that $\mathrm{Gid}_R N < \infty$. Then the following conditions are equivalent:
\begin{enumerate}
  \item $\mathrm{Hid}_R\!\Tor^R_i(M,N) < \infty$ for all $0 \le i \le n$.
  \item $\operatorname{H-dim}_R\!\Tor^R_i(M, \operatorname{Hom}_{R}(\omega,N))< \infty$ for all $0 \le i \le n$.
\end{enumerate}
In any case, we have natural isomorphisms
$$\operatorname{Tor}_i^R(M, \operatorname{Hom}_{R}(\omega,N))\cong \operatorname{Hom}_R(\omega,\operatorname{Tor}_i^R(M,N))$$
for all $0 \le i \le n$. When $i=0$, one such isomorphism is given by the tensor evaluation map
\[
\Phi_{M,N} \colon M\otimes_{R}\operatorname{Hom}_R(\omega, N)
\to \operatorname{Hom}_R(\omega,M\otimes_{R} N ).
\]
\end{theorem}
\begin{proof}
    We start addressing the Gorenstein dimension case. For this, assume initially that $\mathrm{Gid}_R\!\Tor^R_i(M,N) < \infty$ for all $0 \le i \le n$. An application of \cite[Theorem 10.4.7]{DerivedCategoryMethodsInCommutativeAlgebra} yields that $N$ and the modules $\Tor_i^R(M,N)$, with $0\leq i \leq n$ are in $\mathcal{B}_\omega(R)$. Therefore, by Theorem \ref{mainteo}, $$\operatorname{Tor}_i^R(M, \operatorname{Hom}_{R}(\omega,N))\cong \operatorname{Hom}_R(\omega,\operatorname{Tor}_i^R(M,N)),$$
    for all $0\leq i \leq n$ and $\Phi_{M,N}$ is an isomorphism. Thus, for each one of these $i$'s, the module $\Tor_i^R(M, \Hom_R(\omega, N))$ is in $\mathcal{A}_\omega(R)$ by Foxby Equivalence (see \cite[Theorem 3.4.11]{Christensen}), and therefore 
$\operatorname{Gpd}_R \Tor_i^R(M, \Hom_R(\omega, N))<\infty$ due to \cite[Theorem 10.4.4]{DerivedCategoryMethodsInCommutativeAlgebra}. 

    Conversely, assume that $\operatorname{Gpd}_R \Tor_i^R(M, \Hom_R(\omega, N))<\infty$ for all $0\leq i \leq n$. We first prove the required conclusion for $i=0$. We have isomorphisms $$M\otimes_{R}N\cong M\otimes_{R}(\omega\otimes_{R}\operatorname{Hom}_{R}(\omega,N)) 
\cong \omega\otimes_{R}(M\otimes_{R}\operatorname{Hom}_{R}(\omega,N)),$$
where the first isomorphism holds because $N \in \mathcal{B}_\omega(R)$. By \cite[Theorem 10.4.4]{DerivedCategoryMethodsInCommutativeAlgebra}, $M \otimes_R \Hom_R(\omega, N)$ is in $\mathcal{A}_\omega$, and then an application of \cite[Theorem 3.4.11]{Christensen} yields that $M \otimes_R N \in \mathcal{B}_\omega(R)$. Thus, by \cite[Theorem 10.4.7]{DerivedCategoryMethodsInCommutativeAlgebra}, $\operatorname{Gid}_R (M \otimes_R N)<\infty$.

Assume now that $n>0$ and let $0<i\leq  n$. The short exact sequence $$0 \longrightarrow \Omega^i(M)
\longrightarrow R^{n_{i-1}}
\longrightarrow \Omega^{i-1}(M)
\longrightarrow 0$$
induces an exact sequence
$$0\to \operatorname{Tor}_1^R(\Omega^{i-1}(M),N)\to \Omega^{i}(M)\otimes_{R}N\to N^{n_{i-1}}\to \Omega^{i-1}(M)\otimes_{R}N\to 0.$$
By \cite[Theorem~4.1]{OnGorensteinProjectiveInjectiveAndFlatDimensionsAfunctorialDescriptionWithApplications}, we have 
$\operatorname{Gpd}_R\operatorname{Hom}_{R}(\omega,N) < \infty$. 
We have $\operatorname{Gpd}_R\!\left(\Omega^j(M)\otimes_{R}\operatorname{Hom}_{R}(\omega,N)\right) < \infty$ for $j = i-1, i$ by Lemma \ref{Lemma2}. Hence, by the previous case ($i=0$) $\operatorname{Gid}_R\!\left(\Omega^j(M)\otimes_{R} N)\right) < \infty$ for $j = i-1, i$. Thus, the last three terms of the exact sequence have finite $\operatorname{Gid}_R$, and therefore $\operatorname{Gid}_R\!\operatorname{Tor}^R_1(\Omega^{i-1}(M), N) < \infty$. Using the isomorphism $\operatorname{Tor}^R_1(\Omega^{i-1}(M), N)\cong \Tor_{i}^{R}(M,N)$, the result follows for $\operatorname{H-dim}=\operatorname{Gpd}$. 

Now, as $R$-modules with finite projective dimension have finite Gorenstein dimension, and $R$-modules with finite injective dimension have Gorenstein injective dimension (see \cite[Theorem 5.2(c)]{CompleteIntersectionDimensionsandFoxbyClasses}), the result follows for the cases $\operatorname{H-dim}=\operatorname{pd}$ and $\operatorname{H-dim}=\operatorname{CI-dim}$ follow from the classical Christensen-Foxby–Holm theorem \cite[Theorem 10.3.7]{DerivedCategoryMethodsInCommutativeAlgebra} and \cite[Theorem E]{CompleteIntersectionDimensionsandFoxbyClasses}, respectively. 
\end{proof}

\begin{lemma} \label{pdhomwM} Let $R$ be a local ring and let $C$ be a semidualizing module. If $M$ is a finitely generated $R$-module in $\mathcal{B}_C(R)$, then $\depth_R M=\depth_R \Hom_R(C,M)$. 
\end{lemma}
\begin{proof}
    As $M$ is in $\mathcal{B}_C(R)$, then $\Ext_R^i(C, M)=0$ for all $i>0$. Thus, $\depth_R \Hom_R(C,M)=\depth_R M$ by \cite[Lemma 3.1]{AuslanderReitenCinjetivadimensionVanishingofExt}. 
\end{proof}

\begin{corollary}\label{re21} Let $R$ be a local ring of dimension $d$, and let $M$ and $N$ be non-zero finitely generated $R$-modules such that $\operatorname{id}_R N < \infty$. If $\operatorname{Hid}_R (\bigoplus_{i=0}^s \Tor_i^R(M,N))<\infty$ for $s=\min\{d-\depth_R M, d-\depth_R N\}$, then   $\operatorname{H-dim}_R M < \infty$.
\end{corollary}

\begin{proof} Since $\operatorname{id}_{R} N<\infty$, $R$ is Cohen--Macaulay. We may assume that $R$ is complete, and therefore $R$ admits a canonical module $\omega$. By Lemma \ref{pdhomwM}, $\operatorname{pd}_R\Hom_R(\omega,N)=d-\depth_R N$, and by \cite[Corollary 5.3.10]{Christensen}, $\operatorname{Rfd}_R M=d-\depth_R M$. Thus, by Theorem \ref{mainteo2},  $\operatorname{H-dim}_R (\bigoplus_{i=0}^s\Tor_i^R(M,\Hom_R(\omega,N)))<\infty$. Therefore, the result follows from Theorem \ref{cor1}.
\end{proof}

\begin{corollary} \label{cor2u3}  Let $R$ be a local ring of dimension $d$, and let $M$ and $N$ be non-zero finitely generated $R$-modules such that $\operatorname{id}_R \operatorname{Tor}^R_i(M, N) < \infty$ for all $0 \leq i \leq \min\{d-\depth_R M, d-\depth_R N\}$. Then $\operatorname{pd}_R M<\infty$ if and only if $\operatorname{id}_R N<\infty$. 
\end{corollary}
    \begin{proof}
        This is a consequence of Theorem \ref{cor1} and Corollary \ref{re21}. 
    \end{proof}

We can also obtain a version of Corollary \ref{cor2} by replacing projective dimension with injective dimension.
\begin{corollary}\label{corXX} Assume that $R$ is local, and let $M$ be a non-zero finitely generated $R$-module such that $\operatorname{id}_R M < \infty$ and $\operatorname{Gid}_R \operatorname{Tor}_i^R(M,M) < \infty$ for all $0 \leq i \leq \depth R - \depth_R M$. Then $R$ is Gorenstein. 
\end{corollary}
\begin{proof}
    By Corollary \ref{re21}, $\operatorname{G-dim}_R M<\infty$. Now, the result is a consequence of \cite[Theorem 6.3.2]{Christensen}. 
\end{proof}

To finish, we observe another duality but restricted to certain Cohen--Macaulay tensor products. 

\begin{proposition}\label{porw} 
	Let $R$ be a Cohen--Macaulay local ring of dimension $d$ with canonical module $\omega$, and let $M$ and $N$ be non-zero finitely generated $R$-modules such that $N$ is Cohen--Macaulay of dimension $n$. Assume that $\operatorname{H-dim}\in\{\operatorname{pd},\operatorname{G-dim}\}$. 
	\begin{enumerate}
		\item Assume $\operatorname{H-dim}_R N<\infty$. Then $M \otimes_R N$ is Cohen--Macaulay of dimension $n$ and of finite $\operatorname{H-dim}$ if and only if $\operatorname{Tr} M \otimes_R \Ext_R^{d-\depth_R N}(N,\omega)$ is Cohen--Macaulay of dimension $n$ and of finite $\operatorname{Hid}$. In either case, $\operatorname{Hid}_R \Hom_R(M, \Ext_R^{d-\depth_R N}(N,\omega))<\infty$. 
		\item Assume $\operatorname{Hid}_R N<\infty$. If $M \otimes_R N$ is Cohen--Macaulay of dimension $n$ and of finite $\operatorname{Hid}$, then $\operatorname{Tr} M \otimes_R \Ext_R^{d-\depth_R N}(N,\omega)$ is Cohen--Macaulay of dimension $n$ and of finite $\operatorname{H-dim}$. In this case, $\operatorname{H-dim}_R\Hom_R(M,\Ext_R^{d-\depth_R N}(N,\omega))<\infty$. 
		\item Assume $\operatorname{pd}_R N<\infty$. Then $M \otimes_R N$ is Cohen--Macaulay of dimension $n$ and of finite $\operatorname{CI-dim}$ if and only if $\operatorname{Tr} M \otimes_R \Ext_R^{d-\depth_R N}(N,\omega)$ is Cohen--Macaulay of dimension $n$ and of finite $\operatorname{CI-id}$. In either case, $\operatorname{CI-id}_R \Hom_R(M, \Ext_R^{d-\depth_R N}(N,\omega)) <\infty$. 
		\item Assume $\operatorname{id}_R N<\infty$. If $M \otimes_R N$ is Cohen--Macaulay of dimension $n$ and of finite $\operatorname{CI-id}$, then $\operatorname{Tr} M \otimes_R \Ext_R^{d-\depth_R N}(N,\omega)$ is Cohen--Macaulay of dimension $n$ and of finite $\operatorname{CI-dim}$. In this case, $\operatorname{CI-dim}_R\Hom_R(M,\Ext_R^{d-\depth_R N}(N,\omega))<\infty$. 
	\end{enumerate}
\end{proposition}
\begin{proof}
	For a finitely generated $R$-module $X$, set $X^\dagger=\Ext_R^{d-\depth_R X}(X, \omega)$.
	We first prove (1). Note that $\operatorname{Hid}_RN^\dagger<\infty$ by \cite[Corollary 3.2(2)]{OnExtensionModulesOfFiniteHomologicalDimension} and that, by \cite[Proposition 3.6]{OnTheDepthOfTensorProductsOverCohenMacaulayRings}, $\operatorname{Tr} M \otimes_R N^\dagger$ is Cohen--Macaulay of dimension $n$ if and only if $M \otimes_R N$ is. Also, observe that 
    as in the proof of \cite[Proposition 3.6]{OnTheDepthOfTensorProductsOverCohenMacaulayRings}, we can obtain exact sequences:
	\begin{align}
		\label{ret1}  0 \rightarrow \operatorname{Hom}_R(M, N^{\dagger}) \rightarrow (N^{\dagger})^{\oplus m} \xrightarrow{A^T} (N^{\dagger})^{\oplus n} \rightarrow \operatorname{Tr}(M) \otimes_R N^{\dagger} \rightarrow 0, \\ 
		\label{ret2} 0 \rightarrow (\operatorname{Tr}(M) \otimes_R N^{\dagger})^{\dagger} \rightarrow N^{\oplus n} \xrightarrow{A} N^{\oplus m} \rightarrow M \otimes_R N \rightarrow 0.  
	\end{align}
    
    Suppose that $M \otimes_R N$ is Cohen--Macaulay of dimension $n$ and of finite $\operatorname{H-dim}$. Then the exact sequence \eqref{ret2} and the two-out-of-three property for  $\operatorname{H-dim}$ yield that $\operatorname{H-dim}_R((\operatorname{Tr}(M) \otimes_R N^\dagger)^\dagger)<\infty$, which implies $\operatorname{Hid}_R(\operatorname{Tr} M \otimes_R N^\dagger)<\infty$ by \cite[Corollary 3.2(1)]{OnExtensionModulesOfFiniteHomologicalDimension}. This proves the forward implication.

    The converse is proved similarly through an exact sequence 
    $$0 \to (M \otimes_R N)^\dagger \to (N^\dagger)^{\oplus r} \to  (N^\dagger)^{\oplus s} \to \operatorname{Tr} M \otimes_R N^\dagger \to 0,$$
    using the two-out-of-three-property for $\operatorname{Hid}$, and \cite[Corollary 3.2(2)]{OnExtensionModulesOfFiniteHomologicalDimension}.
    
    Regarding the last assertion of (1), note that $\operatorname{Hid}_R N^\dagger<\infty$ by \cite[Corollary 3.2(2)]{OnExtensionModulesOfFiniteHomologicalDimension}. Hence it follows from \eqref{ret1} that $\operatorname{Hid}_R \Hom_R(M,N^\dagger)<\infty$. 
	
	The proofs for (2), (3), and (4) are analogous.
\end{proof}

\section{Finite homological projective dimension of tensor products and their factors}

In this section, we investigate the relationship between the finiteness of homological projective dimensions of tensor products and that of their factors. 
Unlike derived tensor products, tensor products may have finite projective dimension even when neither factor has finite Gorenstein dimension; see \cite[Example 2.7]{OnTheProjectiveDimensionOfTensorProductsOfModules}. Thus, it is natural to ask under what additional conditions the finiteness of homological dimensions of a tensor product implies the corresponding finiteness for its factors.

Celikbas, Dey, and Kobayashi \cite{OnTheProjectiveDimensionOfTensorProductsOfModules} established a freeness criterion for one factor of a tensor product of finite projective dimension, assuming the vanishing of finitely many Ext modules; see the following proposition. In this section, we first investigate analogous results for Gorenstein and complete intersection dimensions. We then consider a related criterion involving the Auslander transpose, and finally establish a freeness criterion for totally reflexive modules in terms of the Gorenstein dimension and the vanishing of Ext modules.

\begin{proposition}\cite[Theorem 1.4(ii)]{OnTheProjectiveDimensionOfTensorProductsOfModules}  Let $R$ be a local ring and let $M$ and $N$ be non-zero finitely generated $R$-modules with $\operatorname{pd}_R (M \otimes_R N) <\infty$.
Assume that $\Ext_R^i(M,R)=0$ for all $1\leq i \leq \operatorname{pd}_R (M \otimes_R N)$. Then $M$ is free and $\operatorname{pd}_R  N<\infty$.
\end{proposition}

We first consider a G-dimension analogue of this proposition. However, as the following example shows, the statement obtained by simply replacing projective dimension with Gorenstein (or complete intersection) dimension does not hold.

\begin{example}\label{example4.2}
By \cite[Theorem]{Independenceofthetotalreflexivityconditionsformodules}, there exist an Artinian local ring $S$ and a finitely generated $S$-module $L$ with $\Ext_S^i(L,S)=0\ne \Ext_S^i(L^*, S)$ for all $i>0$.
Put $R=S[[x]]/(x^2)$ and $N=R/(x)=S$.
Since $R=R\leftarrow S[[x]]$ is a quasi-deformation and $\operatorname{pd}_{S[[x]]} N=\operatorname{pd}_{S[[x]]} S=1$, $N$ has finite complete intersection dimension over $R$.
For a free presentation $S^{\oplus m} \xrightarrow{A} S^{\oplus n} \to L\to 0$, we set $R^{\oplus m} \xrightarrow{xA} R^{\oplus n} \to M \to 0$. Under the identification $R=S \oplus xS$ as $S$-modules, a presentation matrix $xA$ of $M$ can be considered as follows:
$$
S^{\oplus m}\oplus S^{\oplus m} \xrightarrow{
\begin{pmatrix}
0 & 0 \\
A & 0
\end{pmatrix}
} S^{\oplus n}\oplus S^{\oplus n} \to M\to 0,
$$
which means that $M\cong S^{\oplus n}\oplus L$ as $S$-modules. 
On the other hand, $M\otimes_R N\cong N^{\oplus n}$ since $N^{\oplus m} \xrightarrow{xA} N^{\oplus n}$ is the zero map. Therefore $M\otimes_R N$ has finite complete intersection dimension over $R$.
Since $R\cong \Hom_S(R,S)$ as $R$-modules, one has $\Hom_R(X,R)\cong \Hom_R(X,\Hom_S(R,S))\cong \Hom_S(X,S)$ for every $R$-module $X$.
Since an $R$-free resolution gives an $S$-free resolution, for every $i\ge 0$ and  $R$-module $X$, 
$$
\Ext_R^i(X,R)\cong \Ext_S^i(X,S).
$$
Therefore, we have $\Ext_R^i(M,R)=0\ne \Ext_R^i(M^*, R)$ for all $i>0$, in particular, $\operatorname{G-dim}M=\infty$.
\end{example}

Assuming that one of the factors has finite projective dimension, the finiteness of the Gorenstein dimension of the tensor product, together with suitable Ext vanishing conditions, forces the other factor to be totally reflexive. This is the first main result of this section.

\begin{theorem}\label{apd66} 
        Let $R$ be a local ring, and let $M$ and $N$ be non-zero finitely generated $R$-modules. Assume that $\operatorname{G-dim}_R (M \otimes_R N)<\infty$ and $\operatorname{pd}_R N<\infty$. Assume in addition that $\Ext_R^i(M,R)=0$ for all $1\leq i \leq \max\{\operatorname{G-dim}_R (M \otimes_R N), \operatorname{pd}_R N\}$. Then $\operatorname{G-dim}M=0$ and $\operatorname{G-dim}_R (M \otimes_R N)=\operatorname{pd}_R N$.
\end{theorem}

\begin{proof}
Set $n=\max\{\operatorname{G-dim}_R (M \otimes_R N), \operatorname{pd}_R N\}\le \depth R$.
The proof is divided into two main steps. In the first step, we prove the theorem under the additional assumption that $\Tor_i^R(M,N)$ and $\Ext^i_R(\operatorname{Tr}M,N)$ have finite length for every $i>0$.
By \cite[Proposition 7.6.6]{DerivedCategoryMethodsInCommutativeAlgebra}, the soft truncation induces exact triangles $$X \to M\otimes_R^{\mathbf{L}} N\to M\otimes_R N \text{ and } \Hom_R(M,R) \to \RHom_R(M,R)\to Y $$ in the derived category. That is, $\operatorname{H}_i(X)=0$ and $\operatorname{H}^i(Y)=0$ for $i\le 0$, and $\operatorname{H}_i(X)=\Tor_i^R(M,N)$ and $\operatorname{H}^i(Y)=\Ext^i_R(M,R)$ for $i>0$. From the above triangles, the exact triangles 
\begin{equation}\label{ttri}
\begin{aligned}
    & \RHom_R(M\otimes_R N,R) \to \RHom_R(M\otimes_R^{\mathbf{L}} N, R)\to \RHom_R(X,R)\to  \\
    & \RHom_R(N,\Hom_R(M,R)) \to \RHom_R(N,\RHom_R(M,R))\to \RHom_R(N,Y)\to
\end{aligned}    
\end{equation}
are induced. Apply the spectral sequence denoted by ``$^{II}E_2^{pq}=(R^pF)(H^q(\mathcal{A})) \Rightarrow \mathbb{R}^{p+q}(F(\mathcal{A}))$'' in \cite[5.7.9]{Anintroductiontohomologicalalgebra} with ``$F$\! ''$=\Hom_R(-, R)$ and ``$\mathcal{A}$\! ''$ =X$. We get a spectral sequence $$E_2^{pq}=\Ext^p_R(\operatorname{H}_q(X), R) \Rightarrow H^{p+q}=\Ext^{p+q}_R(X,R).$$ If $q\le 0$, then $E_2^{pq}=0$ for all $p\in\mathbb{Z}$ as $\operatorname{H}_q(X)=0$; otherwise, $\operatorname{H}_q(X)=\Tor_q^R(M,N)$ has finite length by the assumption in the first step, and thus $E_2^{pq}=\Ext^p_R(\operatorname{H}_q(X), R)=0$ for any $p<\depth R$. Therefore $E_2^{pq}=0$ if $p+q\le \depth R$, which implies $\Ext^i_R(X,R)=0$ for all $i\le n$ as $n\le \depth R$.

On the other hand, $\Ext_R^i(M\otimes_R N,R)=0$ for all $i>n$ since $\operatorname{G-dim}_R(M \otimes_R N)\le n$. Since $\operatorname{H}^i(Y)=\Ext^i_R(M,R)=0$ for $1\le i\le n$ by assumption, it is seen that $\operatorname{H}^i(Y)=0$ for any $i\le n$, and hence $\Ext_R^i(N,Y)=0$ for any $i\le n$ by \cite[Proposition 7.6.7]{DerivedCategoryMethodsInCommutativeAlgebra}. Also, 
$\Ext^i_R(N, \Hom_R(M,R))=0$ for $i>n$ as $\operatorname{pd}_R N\le n$.
Therefore, \eqref{ttri} are the soft truncation triangles at degree $n$.
It follows from \cite[Proposition 4.2.10]{DerivedCategoryMethodsInCommutativeAlgebra} and $\RHom_R(M\otimes_R^{\mathbf{L}} N, R)\simeq \RHom_R(N,\RHom_R(M,R))$ that $\RHom_R(M\otimes_R N,R)\simeq \RHom_R(N,\Hom_R(M,R))$.

The assumption $\operatorname{G-dim}_R(M \otimes_R N)<\infty$ yields $\operatorname{G-dim}_R(\RHom_R(M\otimes_R N,R))<\infty$, and hence 
$$\operatorname{G-dim}_R\RHom_R(N,\Hom_R(M,R))<\infty$$ by the previous paragraph. Since $\operatorname{pd}_R N<\infty$, it follows from \cite[Theorem 5.6]{GdimensionOverLocalHomomorphisms} that $\operatorname{G-dim}_R(\Hom_R(M,R))<\infty$, and thus $\operatorname{G-dim}_R (\operatorname{Tr}M)<\infty$. The quasi-isomorphism $\RHom_R(M\otimes_R N,R)\simeq \RHom_R(N,\Hom_R(M,R))$ implies that $\Hom_R(M,R)\not=0$ and 
\begin{align*}
\operatorname{G-dim}_R(M \otimes_R N)&=\mathrm{sup}\{ i\ge 0\mid \Ext_R^i(M\otimes_R N,R)\ne 0\} \\
&=\mathrm{sup}\{ i\ge 0\mid \Ext_R^i(N,\Hom_R(M,R))\ne 0\}=\operatorname{pd}_R N;
\end{align*}
by \cite[1.2.7]{Christensen} and \cite[Lemma 1(iii), p.154]{Matsumura}. 
Since $\Ext_R^i(M,R)=0$ for all $1\leq i \leq n$, one has 
$$
\depth_R \operatorname{Tr}M\ge n=\operatorname{G-dim}_R(M \otimes_R N)=\operatorname{pd}_R N,
$$
and thus 
$$
s:=\operatorname{G-dim}_R \operatorname{Tr}M\le \depth R-n=\depth_R(M \otimes_R N)=\depth_R N.
$$
If $s>0$, then the proof of \cite[Lemma 2.2]{TensoringwiththeFrobeniusendomorphism} shows that $\Ext^i_R(\operatorname{Tr}M,N)=0$ for all $1\le i\le s$. Indeed, in the proof of \cite[Lemma 2.2]{TensoringwiththeFrobeniusendomorphism}, the assumption that $M$ is locally free on the punctured spectrum is used only to ensure that $\Ext^i_R(\operatorname{Tr}M,N)$ has finite length, which is assumed here. This forces $\operatorname{G-dim}_R \operatorname{Tr}M=0$, a contradiction; see \cite[Theorem 6.3(ii)]{AscentPropertiesOfAuslanderCategories} for instance.  Hence we must have $s=0$, and therefore $\operatorname{G-dim}_R M=0$.

We now proceed to the second step. In this step, we prove the theorem by induction on $\dim R$. If $\dim R=0$, then the assertion is clear since all modules have finite length. Suppose $\dim R>0$. For each non-maximal prime ideal $\mathfrak{p}\in\Spec R$, we see that $\Tor_i^R(M,N)_\mathfrak{p}=0=\Ext^i_R(\operatorname{Tr}M,N)_\mathfrak{p}$ for every $i>0$. Indeed, if $(M \otimes_R N)_\mathfrak{p}=0$, then it is obvious; otherwise, $\operatorname{G-dim}_{R_\mathfrak{p}} M_\mathfrak{p}=0$ by the induction hypothesis, which yields the desired vanishing of homology together with $\operatorname{pd}_{R_\mathfrak{p}}N_\mathfrak{p}<\infty$. Hence $\Tor_i^R(M,N)$ and $\Ext^i_R(\operatorname{Tr}M,N)$ have finite length for every $i>0$. The assertion follows from the first step.
\end{proof}

When the tensor product has finite complete intersection dimension, we can strengthen the conclusion of Theorem \ref{apd66} as follows.

\begin{corollary}\label{apd66cor}
    Let $R$ be a local ring and let $M$ and $N$ be non-zero finitely generated $R$-modules with $\operatorname{CI-dim}_R (M \otimes_R N)<\infty$ and $\operatorname{pd}_R N<\infty$. Assume that $\Ext_R^i(M,R)=0$ for all $1\leq i \leq \max\{\operatorname{CI-dim}_R (M \otimes_R N), \operatorname{pd}_R N\}.$ Then $\operatorname{CI-dim}_R M=0$.
\end{corollary}

\begin{proof}
Theorem \ref{apd66} gives $\operatorname{G-dim}M=0$ and $\RHom_R( M \otimes_R N, R)\cong \RHom_R(N, \Hom_R(M,R))$.
Since $\RHom_R( M \otimes_R N, R)$ has finite complete intersection dimension, so does $ \RHom_R(N, \Hom_R(M,R))$, and hence, by \cite[Theorem 3.11]{CompleteIntersectionDimensionsForComplexes}, so does $\Hom_R(M,R)$.
As $M$ is totally reflexive, we have  $\operatorname{CI-dim}_R M=0$; see \cite[Lemma 3.5]{OnTheVanishingOfHomologyForModulesOfFiniteCompleteIntersectionDimension}.
\end{proof}

A similar result can also be obtained by assuming the vanishing of certain Ext modules involving the Auslander transpose. In this case, it suffices to assume the vanishing of these Ext modules only up to the projective dimension of $N$.

\begin{proposition}\label{newprop}
    Let $R$ be a local ring, and let $M$ and $N$ be non-zero finitely generated $R$-modules with $\operatorname{pd}_R N<\infty$ and $\operatorname{H-dim}_R(M \otimes_R N)<\infty$. Assume that $\Ext_R^i(\operatorname{Tr} M,R)=0$ for all $1\leq i \leq \operatorname{pd}_R N$. Then $\operatorname{H-dim}_R M<\infty$.
\end{proposition}
\begin{proof}
    Put $n=\operatorname{pd}_R N$. Since $\Ext_R^i(\operatorname{Tr} M,R)=0$ for all $1\leq i \leq n$, $M\cong \Omega^n(L)$ for some finitely generated $R$-module $L$. We have $\Tor_i^R(M,N)\cong \Tor^R_{i+n}(L,N)=0$ for any $i>0$ as $\operatorname{pd}_R N=n$. 
This implies that $M \otimes_R^{\mathbf{L}} N\cong M \otimes_R N$.
By Remark \ref{revision}, we get $\Hdim_R M<\infty$. 
\end{proof}

We next study the case where one factor is totally reflexive, rather than having finite projective dimension. 
Under suitable conditions on the tensor product and the vanishing of its Ext modules, we obtain a criterion that forces the totally reflexive factor to be free. 
We prepare two lemmas for its proof, which use the notion of Tate cohomology. For background and terminology,
we refer the reader to \cite{AvramovMartsinkovsky}.

\begin{lemma}\label{locTateExt}
Let $R$ be a  ring, and let $M, N$ be finitely generated $R$-modules with $\operatorname{G-dim}_R M<\infty$. Then, for every $\mathfrak p\in\operatorname{Spec}(R)$ and $i\in\mathbb Z$, there is  a natural isomorphism
\[
\widehat{\operatorname{Ext}}_R^i(M,N)_{\mathfrak p} \cong \widehat{\operatorname{Ext}}_{R_{\mathfrak p}}^i(M_{\mathfrak p},N_{\mathfrak p}).
\]
\end{lemma}
\begin{proof}

Since \(\operatorname{G-dim}_R M<\infty\), the module \(M\) admits
a complete resolution; see
\cite[Theorem~3.1]{AvramovMartsinkovsky}. Thus, there exists a diagram
\[
T\xrightarrow{\tau}P\xrightarrow{\pi}M,
\]
where \(P\to M\) is a projective resolution, \(T\) is a totally
acyclic complex of finitely generated projective \(R\)-modules, and
\(\tau_j:T_j\to P_j\) is an isomorphism for all \(j\gg0\). Fix $\mathfrak p\in\operatorname{Spec} R$. The exactness of the localization guarantees that $T_{\mathfrak p}$ is acyclic and that $P_{\mathfrak p}\to M_{\mathfrak p}$ remains a projective resolution. Since each $T_j$ is finitely generated projective, then $$\operatorname{Hom}_R(T,R)_{\mathfrak p} \cong \operatorname{Hom}_{R_{\mathfrak p}}(T_{\mathfrak p},R_{\mathfrak p}).$$
The acyclicity of $\operatorname{Hom}_R(T,R)$ thus implies that $T_{\mathfrak p}$ is a totally acyclic complex of projective modules over $R_{\mathfrak p}$. Hence, $T_{\mathfrak p} \to P_{\mathfrak p} \to M_{\mathfrak p}$ is a complete resolution of $M_{\mathfrak p}$. Since localization commutes with both homology and $\operatorname{Hom}$ on finitely generated projective modules, we obtain canonical isomorphisms:
\[
\widehat{\operatorname{Ext}}_R^i(M,N)_{\mathfrak p} = \operatorname{H}^i(\operatorname{Hom}_R(T,N))_{\mathfrak p} \cong \operatorname{H}^i(\operatorname{Hom}_{R_{\mathfrak p}}(T_{\mathfrak p},N_{\mathfrak p})) = \widehat{\operatorname{Ext}}_{R_{\mathfrak p}}^i(M_{\mathfrak p},N_{\mathfrak p}),
\]
completing the proof.
\end{proof}

The lemma below provides a criterion of freeness that will play a key role in the proof of Theorem \ref{totrefExt}.

\begin{lemma}\label{lemta2}
Let $(R,\mathfrak m,k)$ be a local ring of depth $t\geq2$, and let
$M,N$ be non-zero finitely generated $R$-modules. Then $N$ is free if the following conditions hold:
\begin{enumerate}
    \item $N$ is totally reflexive and $g:=\operatorname{G-dim}_R(M\otimes_RN)<\infty$.
    \item $\widehat{\Ext}_R^i(M\otimes_RN,N)$ and $\Ext_R^j(M\otimes_RN,R)$ have finite length for every $i\in\mathbb Z$ and $j>0$.
    \item $\Ext_R^{t-1}(M\otimes_RN,N)=0$, and $\Ext_R^t(M\otimes_R N,N)=0$ if $g=t$.
\end{enumerate}
\end{lemma}

\begin{proof}
Set $L=M\otimes_RN$. Passing to the completion, we may assume that $R$ is complete. Set $d=\dim R$, and let
$D=(0\to D_d\to\cdots\to D_0\to0)$ be the normalized dualizing complex, so that
$D_i\cong\bigoplus_{\dim R/\mathfrak p=i}E_R(R/\mathfrak p)$.
Since $\depth R=t$, the complex $D$ is exact in degrees $0,\ldots,t-1$.
Writing $K_i=\ker(D_i\to D_{i-1})$, with $K_0=D_0=E_R(k)$, we thus have exact sequences
$$
0\to K_i\to D_i\to K_{i-1}\to0,
$$
and $\id_RK_i<\infty$ for $1\leq i\leq t$.
For finitely generated $R$-modules $X,Y$ and an injective $R$-module $I$, one has 
\begin{equation}\label{2.1no}
\Tor_j^R(X,\Hom_R(Y,I))\cong\Hom_R(\Ext_R^j(X,Y),I);
\end{equation}
see \cite[Lemma 2.1]{AuslanderReitenConjectureforNormalRings} for instance.
Suppose that $Y$ is totally reflexive. For $1\le i\leq t$, one has $\Tor_1^R(Y^*, K_{i-1})=0$ by $\id_RK_{i-1}<\infty$ and \cite[Theorem 9.3.41]{DerivedCategoryMethodsInCommutativeAlgebra}. Hence
\begin{equation}\label{2.1no2}
0\to Y^*\otimes_R K_i\to Y^*\otimes_R D_i\to Y^*\otimes_R K_{i-1}\to0
\end{equation}
is exact, and \eqref{2.1no} gives $\Tor_j^R(X,Y^*\otimes_RD_i)\cong\Tor_j^R(X,\Hom_R(Y,D_i))\cong \Hom_R(\Ext_R^j(X,Y),D_i)$ for all $j\ge 0$.
This right-hand side vanishes for $i>0$ if $\Ext_R^j(X,Y)$ has finite length; see \cite[Lemma 2.2]{AuslanderReitenConjectureforNormalRings}.
Therefore, the long exact sequences induced by \eqref{2.1no2} give isomorphisms
\begin{align}\label{fltor}
\Tor_j^R(X,Y^*\otimes_RK_i)\cong\Tor_{j+1}^R(X,Y^*\otimes_RK_{i-1})\cong\cdots &\cong\Tor_{j+i}^R(X,Y^*\otimes_RK_0) \\
&\cong\Hom_R(\Ext_R^{j+i}(X,Y),E_R(k)) \notag
\end{align}
for $0\leq i\leq t$ whenever $Y$ is totally reflexive and $\Ext_R^h(X,Y)$ has finite length for all $h\ge j$.

By (1) and (2), $L_{\mathfrak p}$ is totally reflexive for every non-maximal prime ideal $\mathfrak p$, since it has finite Gorenstein dimension and $\Ext_{R_{\mathfrak p}}^{>0}(L_{\mathfrak p},R_{\mathfrak p})=0$.
Lemma \ref{locTateExt} gives that $\Ext_R^j(L,N)$ has finite length for every $j>0$.  Also, 
$$
\Ext_R^j(\operatorname{Tr}_RN,L^*)_{\mathfrak p}\cong\widehat{\Ext}_R^j(\operatorname{Tr}_RN,L^*)_{\mathfrak p}\cong\widehat{\Ext}_R^{j-2}(N^*,L^*)_{\mathfrak p}\cong\widehat{\Ext}_R^{j-2}(L,N)_{\mathfrak p}=0
$$
for all $j>0$ and non-maximal prime ideals $\mathfrak p$.
Hence $\Ext_R^j(\operatorname{Tr}_RN,L^*)$ has finite length for $j>0$.
Again by \eqref{2.1no} and \cite[Lemma 2.2]{AuslanderReitenConjectureforNormalRings}, $\Tor_j^R(\operatorname{Tr}_RN,L\otimes_RD_i)\cong\Hom_R(\Ext_R^j(\operatorname{Tr}_RN,L^*),D_i)=0$ for all $i,j>0$.
This implies that the evaluation map $N^*\otimes_RL\otimes_RD_i\to\Hom_R(N,L\otimes_RD_i)$ is an isomorphism for $i>0$; see  \cite[Theorem 2.8]{Stablemoduletheory}.

Take $Y=R$ if $g<t$ and $Y=N$ if $g=t$, so that $\Ext_R^t(L,Y)=0$.
Since $\Ext_R^j(L,R)$ and $\Ext_R^j(L,N)$ have finite length for every $j>0$, (3) and \eqref{fltor} give
\begin{align*}
&\Tor_1^R(L,N^*\otimes_RK_{t-2})\cong\Hom_R(\Ext_R^{t-1}(L,N),E_R(k))=0, \\
&\Tor_1^R(L,Y^*\otimes_RK_{t-1})\cong\Hom_R(\Ext_R^t(L,Y),E_R(k))=0.
\end{align*}
The first vanishing makes the top row of the following commutative diagram exact:
\[
{\small\begin{tikzcd}[column sep=huge]
N^*\otimes_RL\otimes_RK_t
\arrow[r,"N^* \otimes f"] \arrow[d,"g"']
 &
N^*\otimes_RL\otimes_RD_t
\arrow[r]
\arrow[d,"\cong"'] &
N^*\otimes_RL\otimes_RD_{t-1}
\arrow[d,"\cong"'] \\
\Hom_R(N,L\otimes_RK_t)
\arrow[r,"{\Hom_R(N,f)}"] &
\Hom_R(N,L\otimes_RD_t)
\arrow[r] &
\Hom_R(N,L\otimes_RD_{t-1}),
\end{tikzcd}}
\]
where the vertical maps are the evaluation maps and $f$ is the natural map $L\otimes_RK_t\to L\otimes_RD_t$ induced by the injection $K_t\hookrightarrow D_t$.
The exactness of the top row implies that for every $\phi\in\Hom_R(N,L\otimes_RK_t)$, there exists $\psi\in N^*\otimes_RL\otimes_RK_t$ such that $f\phi=fg\psi$, and hence $\operatorname{im}(\phi-g\psi)\subseteq\ker f$.
Note that $g\psi$ factors through a projective module since $\coker g=\underline{\Hom}_R(N,L\otimes_RK_t)$.

The second vanishing and \eqref{2.1no2} make $Y^*\otimes f: Y^*\otimes_R L\otimes_RK_t\to Y^*\otimes_RL\otimes_RD_t$ is injective.
Hence $Y^*\otimes_R \iota: Y^*\otimes_R (\ker f) \to Y^*\otimes_R L\otimes_RK_t$ induced by $\iota: \ker f\hookrightarrow L\otimes_RK_t$ is the zero map.
Since $k\otimes_R Y^*\otimes_R \iota=0$ and $k\otimes_R Y^*\ne 0$, one has $k\otimes_R  \iota=0$, which means $\ker f\subseteq \m(L\otimes_RK_t)$.

The natural surjection $K_t\twoheadrightarrow H_t(D)$ induces a surjection $k\otimes_RK_t\twoheadrightarrow k\otimes_RH_t(D)$.
As $H_t(D)$ is non-zero and finitely generated, one has $k\otimes_RH_t(D)\ne 0$, and hence $k\otimes_RK_t\ne 0$.
Since $M$ is non-zero and finitely generated, we can choose a surjection $\tau: M\otimes_RK_t\otimes_R k\to k$ and an element $u\in M\otimes_RK_t$ with $\tau(u\otimes 1)=1$.
Let $\phi: N\to N\otimes_R M\otimes_RK_t:x\mapsto x\otimes u$.
The composition
$$
N\xrightarrow{\phi} N\otimes_R M\otimes_RK_t\xrightarrow{\pi} N\otimes_R M\otimes_RK_t\otimes_R k\xrightarrow{N \otimes \tau} N\otimes_R k
$$ 
is the natural surjection, where $\pi$ is the natural surjection.
By the preceding two paragraphs, there exists $\psi\in N^*\otimes_RL\otimes_RK_t$ such that $\operatorname{im}(\phi-g\psi)\subseteq\ker f\subseteq\m(L\otimes_RK_t)=\ker(\pi)$, and thus $\pi\phi=\pi g\psi$.
Hence the natural surjection $N\to N\otimes_R k$ factors through $g\psi$, and hence through a free module.
Every map $N\to N\otimes_Rk$ factors through the natural surjection, so $\Tor_1^R(\operatorname{Tr}_RN,N\otimes_Rk)\cong\underline{\Hom}_R(N,N\otimes_Rk)=0$.
Thus $N$ is free by \cite[Lemma 2.3]{AuslanderReitenConjectureforNormalRings}.
\end{proof}

We are now ready to state the final main result of this section. 
A finitely generated $R$-module $M$ is said to satisfy Serre's condition $(S_n)$ if $\depth_{R_{\mathfrak p}} M_{\mathfrak p}\ge \min\{n,\dim R_{\mathfrak p}\}$ for every $\mathfrak p\in\Spec R$. Recall that $\operatorname{NF}(N)=\{\mathfrak p \in \Spec R\mid N_{\mathfrak p}$ is not a free $R_{\mathfrak p}$-module $\}$ is the nonfree locus of $N$.

\begin{theorem}\label{totrefExt}
Let $R$ be a local ring satisfying $(S_2)$, and let $M,N$ be non-zero finitely generated $R$-modules. Let $n\in\{0,1\}$. Then $M$ is totally reflexive and $N$ is free if the following conditions hold:
\begin{enumerate}
    \item $N$ is totally reflexive and locally free in codimension one.
    \item $M\otimes_RN$ satisfies $(S_n)$ and $\operatorname{G-dim}_R(M\otimes_RN)<\infty$.
    \item $\Ext_R^i(M\otimes_RN,N)=0$ for every $1\leq i\leq \dim R-n$.
\end{enumerate}
\end{theorem}

\begin{proof}
Set $L=M\otimes_RN$.
Suppose that $N$ is not free. Then, the maximal ideal belongs to $\operatorname{NF}(N)\cap\Supp_RM$.
Choose a minimal element $\mathfrak p$ of $\operatorname{NF}(N)\cap\Supp_RM$. 
In particular, $N_{\mathfrak p}$ is non-zero and totally reflexive.
Since $N$ is locally free in codimension one, we have $\operatorname{ht}\mathfrak p\geq2$.
Then, $t=\depth R_{\mathfrak p}\geq2$ by $(S_2)$, and $\depth L_{\mathfrak p}\geq n$ by assumption (2). 
The Auslander--Bridger formula gives
$$
g:=\operatorname{G-dim} L_{\mathfrak p}=t-\depth L_{\mathfrak p}\leq t-n.
$$

Since $t-n\leq \dim R-n$, assumption (3) also gives $\Ext_{R_{\mathfrak p}}^{t-1}(L_{\mathfrak p},N_{\mathfrak p})=0$ and $\Ext_{R_{\mathfrak p}}^t(L_{\mathfrak p},N_{\mathfrak p})=0$ if $n=0$. Let $\mathfrak q\subsetneq\mathfrak p$ be a prime ideal. 
By the minimality of $\mathfrak p$, either $L_{\mathfrak q}=0$ or $N_{\mathfrak q}$ is free. 
Moreover, if $L_{\mathfrak q}\neq0$, then $N_{\mathfrak q}$ is a non-zero free module, and hence $M_{\mathfrak q}$ is totally reflexive by (2) and (3).
Thus, Lemma \ref{locTateExt} shows that $\widehat{\Ext}_{R_{\mathfrak p}}^i(L_{\mathfrak p},N_{\mathfrak p})$ has finite length for every $i\in\mathbb Z$.
The assumption (3) yields $\Ext_{R_{\mathfrak q}}^j(L_{\mathfrak q},R_{\mathfrak q})=0$ for $1\leq j\leq g$ , while the same vanishing for $j>g$ follows. Thus $\Ext_{R_{\mathfrak p}}^j(L_{\mathfrak p},R_{\mathfrak p})$ has finite length for every $j>0$.
Lemma~\ref{lemta2} therefore implies that $N_{\mathfrak p}$ is free over $R_{\mathfrak p}$, contradicting $\mathfrak p\in\operatorname{NF}(N)$.
We have thus shown that $N$ is free. Once $N$ is free, the total reflexivity of $M$ follows immediately from (2) and (3).
\end{proof}

When $M=R$ or $N=R$, the conclusion of Theorem \ref{totrefExt} also follows from \cite[Corollary 2.12(2)]{AuslanderReitenConjectureforNormalRings} and \cite[Proposition 5.3]{OnExtensionModulesOfFiniteHomologicalDimension}, respectively. Our result allows a more general factor, with the hypotheses formulated in terms of $M\otimes_R N$.
The following example shows that the restriction $n\in\{0,1\}$ in Theorem \ref{totrefExt} is essential.

\begin{example}
Let $R=k[[x,y,z,w]]/(xy-zw)$ be a three-dimensional local hypersurface with an isolated singularity.
Take $M=R$ and $N=(x,z)R$. 
Then $R$ satisfies $(S_2)$.
Since $\depth_R N=\depth R/(x,z)R+1=\depth k[[y,w]]+1=3$ and $R$ is Gorenstein and has an isolated singularity, $N=M\otimes_R N$ is locally free in codimension one and totally reflexive, and thus it satisfies $(S_2)$.
Since $N$ is an ideal of $R$, it is locally free of rank one on the punctured spectrum of $R$. However, its minimal number of generators is two, and thus it is not free.
Let $\overline{(-)}=(-)\otimes_R R/xR$. 
The scalar multiplication map $\overline{R} \to \Hom_{\overline{R}}(\overline{N},\overline{N})$ is locally an isomorphism on the punctured spectrum.
Since both modules of the map have depth two and the kernel and cokernel have finite length, the map is an isomorphism. The natural commutative diagram
\[
{\small\begin{tikzcd}
R \arrow[r] \arrow[d, two heads]
& \Hom_R(N,N) \arrow[d] \\
\overline{R}  \arrow[r,"\cong"]
& \Hom_{\overline{R}}(\overline{N},\overline{N})\cong \Hom_R(N,\overline{N})
\end{tikzcd}}
\]
shows that the right vertical map is surjective.
The long exact sequence obtained by applying $\Hom_R(N,-)$ to $0\to N\xrightarrow{x} N \to \overline{N} \to 0$ implies that multiplication by $x$ on $\Ext_R^1(N,N)$ is injective.
As $\Ext_R^1(N,N)$ has finite length, it must be zero.
Thus, $R$, $M$, and $N$ satisfy the assumptions of Theorem \ref{totrefExt} for $n=2$, but not its conclusion that $N$ is free.
Taking a formal power series extension of this example, we obtain counterexamples to the statement of Theorem \ref{totrefExt} for $n \ge 3$ as well.
\end{example}

\section{Finite homological injective dimension of tensor products and their factors}

In this section, we study the consequences of the finiteness of homological injective dimensions of the tensor product when one of its factors has also finite homological injective dimension.  More precisely, for non-zero finitely generated $R$-modules $M$ and $N$, we  obtain results with the conditions (1) $\operatorname{id}_R (M \otimes_R N)<\infty$ and $\operatorname{Gid}_R N<\infty$; and (2) $\operatorname{Gid}_R (M \otimes_R N)<\infty$ and $\operatorname{id}_R N<
\infty$. In these settings, we establish injective analogues of results in Section 4. In addition,  under setting (1), we  provide a criterion for the finiteness of projective dimension of $M$ and injective dimension of $N$ in terms of vanishing of local cohomology of $N$.

We first start by establishing  an injective version of  Theorem \ref{apd66}.

\begin{theorem}\label{mainID} Let $R$ be a Cohen--Macaulay local ring, and let $M$ and $N$ be non-zero finitely generated $R$-modules. Let $n$ be a non-negative integer, and assume that $\Ext_R^i(M,R)=0$ for all $1 \leq i \leq n$.
\begin{enumerate}
    \item If $n=\operatorname{Rfd}_R (M \otimes_R N)$,  $\operatorname{id}_R(M \otimes_R N)<\infty$, $\operatorname{Gid}_R N<\infty$, then $M$ is free and $\operatorname{id}_R N<\infty$. 
    \item If $n={\rm max}\{\operatorname{Rfd}_R(M \otimes_R N), \operatorname{Rfd}_R N\}$, $\operatorname{Gid}_R(M \otimes_R N)<\infty$ and $\operatorname{id}_R N<\infty$, then 
      $\operatorname{G-dim}_R M=0$.
    \item  If $n={\rm max}\{\operatorname{Rfd}_R(M \otimes_R N), \operatorname{Rfd}_R N\}$, $\operatorname{CI-id}_R(M \otimes_R N)<\infty$ and $\operatorname{id}_R N<\infty$, then 
      $\operatorname{CI-dim}_R M=0$.
\end{enumerate}
\end{theorem}
\begin{proof}
In each case, we may assume that $R$ is complete and hence admits a canonical module $\omega$. By Theorem \ref{mainteo2},   $$M \otimes_R \Hom_R(\omega, N)\cong \Hom_R(\omega, M\otimes_R N),$$ 
    and $M \otimes_R \Hom_R(\omega, N)$ 
    has finite  projective dimension, finite Gorenstein dimension and finite complete intersection dimension in (1), (2) and (3), respectively.  

   In case (1), we have that $\operatorname{pd}_R (M \otimes_R \Hom_R(\omega, N))=\operatorname{Rfd}_R (M \otimes_R N)$, and thus an application of  \cite[Theorem 1.4]{OnTheProjectiveDimensionOfTensorProductsOfModules} implies that $M$ is free. Consequently $\operatorname{id}_R N<\infty$ as $\operatorname{id}_R (M \otimes_R N)<\infty$, and (1) is proved. 

  For (2) and (3), note that $M \otimes_R N$ and  $N$ are  in $\mathcal{B}_\omega(R)$. Then considering the isomorphism above and Lemma \ref{pdhomwM}, we obtain the following equalities: 
   \begin{align*}
\operatorname{Rfd}_R(M \otimes_R \Hom_R(\omega,N))
= \operatorname{Rfd}_R \Hom_R(\omega,M\otimes_R N)
&= \depth R-\depth_R \Hom_R(\omega,M\otimes_R N)\\
&= \depth R-\depth_R(M\otimes_R N), \\
\operatorname{Rfd}_R \Hom_R(\omega, N)=\depth R-\depth_R \Hom_R(\omega,N)&=\depth R-\depth_R N.
\end{align*}
In addition, $\operatorname{pd}_R \Hom_R(\omega, N)<\infty$ by  \cite[Theorem 3.4.11]{Christensen}. Therefore  (2) and (3) follow from Theorem \ref{apd66} and Corollary \ref{apd66cor}.
\end{proof}

Recall that a finitely generated $R$-module $M$ is said to be a \textit{Gorenstein module} over a (Noetherian) local ring  $R$ if $M$ is  maximal Cohen--Macaulay of finite injective dimension.

\begin{corollary}\label{lemfs}
     Let $R$ be a Cohen--Macaulay local ring, and let $M$ and $N$ be non-zero finitely generated $R$-modules such that $\operatorname{id}_R (M \otimes_R N)<\infty$ and that $\operatorname{Gid}_R N<\infty$. If $M \otimes_R N$ is maximal Cohen--Macaulay, then $M$ is free and $N$ is a Gorenstein module.
\end{corollary}

Regarding Theorem \ref{mainID}(1), the following example shows that if we consider there $1\leq i \leq n-1$ instead of $1\leq i \leq n$, then the result may fail.

\begin{example} Let $R=k[[x,y,z]]/(z^2)$, which is a two-dimensional local hypersurface, and hence is a Gorenstein ring. Set $M=R/(x^2,xz,y)$ and $N=R/(x)$. Note that $M\otimes_R N\cong M/xM\cong R/(x,y)$. Since $x,y$ is an $R$-regular sequence, note that $M\otimes_R N$ and $N$ have both finite projective dimension, and hence also finite injective dimension. Moreover, note that $\depth_R (M \otimes_R N)=0$ and  $\depth_R N=1$, and that, by the Auslander-Buschbaum formula, $\operatorname{Rfd}_R (M\otimes_R N)=\operatorname{pd}_R (M \otimes_R N)=2$. Also $\Ext^1_R(M,R)=0$ as $M$ has finite length and $\depth R=2$. 

However, $\pd_R M=\infty$. Suppose, to the contrary, that $\pd_R M<\infty$. Since $yM=0$ and $y$ is an $R$-regular element which is not contained in the square of the maximal ideal of $R$, we have that $\pd_A M<\infty$, where $A=R/yR\cong k[[x,z]]/(z^2)$; see \cite[Corollary 27.5]{LocalRings}. In the category of $A$-modules,  $M\cong A/(x^2,xz)A$ and $\Omega_A M=(x^2,xz)A\cong (x,z)A=\Omega_A k$, where the isomorphism follows from the fact that $x$ is $A$-regular. This implies $\pd_A k<\infty$, which contradicts the fact that $A$ is singular.
\end{example}

In analogy to Proposition \ref{newprop}, we obtain the following result. 
\begin{proposition}\label{newpropid}
    Let $R$ be a local ring, and let $M$ and $N$ be non-zero finitely generated $R$-modules. Assume $\Ext_R^i(\operatorname{Tr} M,R)=0$ for all $1\leq i \leq \operatorname{Rfd}_R N$. If $\operatorname{id}_R N<\infty$ and $\operatorname{Hid}_R (M \otimes_R N)<\infty$, then $\operatorname{H-dim}_R M<\infty$.
\end{proposition}
\begin{proof}
 Since $\operatorname{id}_R N<\infty$,  $R$ is Cohen--Macaulay. Passing to the completion, we may assume that $R$ is complete, and therefore admits a canonical module $\omega$. It follows from Theorem \ref{mainteo2} that  $\operatorname{H-dim}(M \otimes_R \Hom_R(\omega, N))<\infty$. In addition, by Foxby equivalence over Cohen--Macaulay rings (\cite[Theorem 3.4.11]{Christensen}) and Lemma \ref{pdhomwM}, $\operatorname{pd}_R\Hom_R(\omega, N)=\depth_R R-\depth_R\Hom_R(\omega, N)=\depth_R R-\depth_R N=\operatorname{Rfd}_R N$. The result now is a consequence of Proposition \ref{newprop}.
\end{proof}

Now,  in another direction,  with the conditions that $\operatorname{id}_R (M \otimes_R N)<\infty$ and that $\operatorname{Gid}_R N<\infty$ for non-zero finitely generated modules $M$ and $N$ over a Cohen--Macaulay local ring $R$, we establish a criterion for the finiteness
of the projective dimension of $M$ and the injective dimension of $N$ via vanishing of local cohomology.

\begin{theorem}\label{refif}
Let $R$ be a Cohen--Macaulay local ring of dimension $d$, and let $M$ and $N$ be non-zero finitely generated $R$-modules. Assume that  $\operatorname{id}_R (M \otimes_R N)<\infty$ and that $\operatorname{Gid}_R N<\infty$. If $H_{\mathfrak{m}}^i(N)=0$ for all $\depth_R (M \otimes_R N) \leq i \leq d-1$, then $\operatorname{pd}_R M<\infty$ and $N$ is a Gorenstein module.
\end{theorem}
\begin{proof}
We may assume that $R$ is complete, and hence it admits a canonical module $\omega$. In addition, if $M \otimes_R N$ is maximal Cohen--Macaulay, then the result follows from Corollary \ref{lemfs}. Thus,  we may also assume that $M \otimes_R N$ is not maximal Cohen--Macaulay. 

Write $N=\omega^{m} \oplus L$, where $m\geq 0$ and $L$ is an $R$-module such that $\omega$ is not a direct summand of $L$. We claim that $L=0$. Indeed, by contradiction assume that $L$ is non-zero.  Since $\operatorname{id}_R (M \otimes_R N)<\infty$ and $\operatorname{Gid}_R N<\infty$, we have $\operatorname{id}_R(M \otimes_R L)<\infty$ and $\operatorname{Gid}_R L<\infty$. Also, as the depth of the direct sum of two non-zero finitely generated $R$-modules is the minimum of the depth of them, note that  $\depth_R N= \depth_R L$ and $\depth_R (M \otimes_R N)\leq \depth_R (M \otimes_R L)$. Moreover,  $\depth_R (M \otimes_R L)\leq d-1$, since otherwise $L$ is a direct sum of finite copies of $\omega$ because of Corollary \ref{lemfs} and \cite[3.3.28(a)]{BH}. Therefore, by assumption, $H_{\mathfrak{m}}^i(L)=0$ for all $\depth_R (M \otimes_R L)\leq i \leq d-1$, and hence an application of \cite[Corollary 3.5.9]{BH} yields $\Ext_R^i(L, \omega)=0$ for all $1\leq i \leq d-\depth_R (M \otimes_R L)$. In addition, since $\operatorname{id}_R(M\otimes_R L)<\infty$,  $\operatorname{pd}_R \Hom_R(\omega, M \otimes_R L)<\infty$ by \cite[Theorem 3.4.11]{Christensen}. In view of Lemma \ref{pdhomwM},  the $R$-modules $\Hom_R(\omega, M \otimes_R L)$ and $M \otimes_R L$ have the same depth, and hence  $\operatorname{pd}_R \Hom_R(\omega, M \otimes_R L)=d-\depth_R(M \otimes_R L)$ by the Auslander-Buschbaum formula. Thus, by \cite[Corollary 3.14]{OnTheProjectiveDimensionOfTensorProductsOfModules}, there is a surjective homomorphism $L^{\mu(M)} \to \omega$. Thus, we have an exact sequence 
$$0 \to T \to L^{\mu(M)} \to \omega \to 0.$$
Given that $\operatorname{Gid}_R L<\infty$, then $\operatorname{Gid}_R T<\infty$ and in particular $\Ext_R^1(\omega, T)=0$. Consequently, the exact sequence above splits, concluding that $L^{\mu(M)} \cong \omega \oplus T$. As $R$ is complete and $\omega$ is indecomposable, Krull-Schmidt theorem shows that $\omega$ is a direct summand of $L$, which is a contradiction. This proves the claim.

Now, to finish, as $L=0$, then  $N\cong \omega^m$; see \cite[3.3.28(a)]{BH}. Since $\operatorname{id}_R (M \otimes_R N)<\infty$, an application of  Foxby equivalence over Cohen--Macaulay local rings (\cite[Theorem 3.4.11]{Christensen}) gives that $\operatorname{pd}_R M<\infty$. 
\end{proof}

It follows from Foxby equivalence over a Cohen--Macaulay local ring $R$ with canonical module  $\omega$ (see \cite[Theorem 3.4.11]{Christensen}) that if $M$ is an $R$-module and $N$ is a maximal Cohen--Macaulay $R$-module of finite injective dimension such that $\operatorname{id}_R (M \otimes_R N)<\infty$, then $\operatorname{pd}_R M<\infty$; see also \cite[3.3.28(a)]{BH}.  As a consequence of Theorem \ref{refif}, we show that this fact remains true if we assume that $M$ is finitely generated and replace the assumption on $N$ with that of having finite Gorenstein injective dimension.

\begin{corollary} \label{GidofMCM} Let $R$ be a Cohen--Macaulay local ring, and let $M$ and $N$ be non-zero finitely generated $R$-modules such that $\operatorname{id}_R (M \otimes_R N)<\infty$. If $\operatorname{Gid}_R N<\infty$ and $N$ is maximal Cohen--Macaulay, then $\operatorname{pd}_R M<\infty$ and $\operatorname{id}_R N<\infty$. 
\end{corollary}
\begin{proof}
    If $N$ is maximal Cohen--Macaulay, then $H_{\mathfrak{m}}^i(N)=0$ for all $i\not=d$. Then the result follows from the previous theorem. 
\end{proof}

We finish this section with an example of  finitely generated  modules $M$ and $N$ over a Cohen--Macaulay local ring $R$ such that $N$ is not maximal Cohen--Macaulay with $\operatorname{Gid}_R N<\infty$ and  $H_{\mathfrak{m}}^i(N)=0$ for all $\depth(M \otimes_R N) \leq i \leq \dim(R)-1$. Thus, this example illustrates the importance of assuming finite injective dimension of the tensor product in Theorem \ref{refif}. 

\begin{example}\label{cex}
Let $R=k[[x,y,z]]/(xyz)$, which is a two-dimensional local hypersurface, and hence is a
Gorenstein ring. Let  $M=R/(x,y)$ and $N=R/(x^2z,xz^2)$. Then we have that:
\begin{enumerate}
    \item $\depth_R N=0$ and $\dim N=2$, and hence $N$ is not maximal Cohen--Macaulay.
    \item $H_{\mathfrak{m}}^1(N)=0$.
    \item $\depth (M \otimes_R N)=1$.
    \item $M\otimes_R N \cong M$ has infinite projective dimension. 
\end{enumerate}

Indeed,  since the minimal primes of $N$ are $xR$ and $zR$, we have $\dim N=2$. Moreover, the map sending $1\in R$ to $\overline{xz}\in N$ induces an embedding of the residue field into $N$, and hence $\depth_R N=0$. This proves (1).

To show (2), in view of \cite[Corollary 3.5.9]{BH}, we shall prove $\Ext_R^1(N,R)=0$ . Setting $I=(x^2z, xz^2)R$, the vanishing of Ext desired holds if $\Hom_R(R,R) \to \Hom_R(I,R)$ is surjective. Let $f\in \Hom_R(I,R)$, $a=f(x^2z)$, and $b=f(xz^2)$. Then $za=f(x^2z^2)=xb$ and $ya=0=yb$. Since $(0:_Ry)=xzR$, we can write $a=xzc$ and $b=xzd$ for some $c,d\in R$. As $zc-xd\in(0:_R xz)=yR$, we have $\overline{zc}=\overline{xd}$ in $R/yR$. Noting that $x$ and $z$ are prime elements of $R/yR\cong k[[x,z]]$, $\overline{c}=\overline{xr}$ and $\overline{d}=\overline{zr}$ in $R/yR$ for some $r\in R$. We see that $f(x^2z)=a=xzc=x^2zr$ and $f(xz^2)=b=xzd=xz^2r$ as $xyzR=0$. Since  the  elements $x^2z$ and $xz^2$ generate $I$, this shows that $f$ is a restriction to $I$ from the multiplication map by $r$ on $R$.

To see (3) and (4), note that $M=R/(x,y)\cong k[[z]]$ and $M \otimes_R N=M$.
Noting that $z$ is regular on $M$, we see that $\depth (M \otimes_R N)=1$. In addition,  the quotient of $M$ by that elements is $k$, which has infinite projective dimension over $R$. Hence  $\operatorname{pd}_R M=\infty$.
\end{example}

\section{Complete intersection dimensions and finite Tor vanishing}

In this section, we show that the vanishing of finitely many Tor modules, together with the finite complete intersection dimension of the tensor product, implies that both factors have finite complete-intersection dimension. 
In \cite{OnTheVanishingOfTheThetaInvariantAndAConjectureOfhunekeAndWiegand}, the following is stated under the assumption that all positive Tor modules vanish.

\begin{proposition}[{\cite[Remark 5.5]{OnTheVanishingOfTheThetaInvariantAndAConjectureOfhunekeAndWiegand}}]\label{C5.5} Let $Q$ be a Noetherian local ring, $x \in Q$ be a regular element, and set $R=Q/xQ$. Let $M$ and $N$ be finitely generated $R$-modules. If $\operatorname{pd}_Q( M \otimes_R N)<\infty$ and $\Tor_i^R(M,N)=0$ for all $i>0$, then $\operatorname{pd}_R M<\infty$ or $\operatorname{pd}_R N<\infty$.  
\end{proposition}

The focus of this section is whether the vanishing of finitely many Tor modules can similarly imply the finiteness of the homological dimensions of the factors.
Celikbas, Dey, and Kobayashi proved that if $M$ and $N$ are non-zero finitely generated modules over a local ring $R$ such that $\operatorname{pd}_R(M\otimes_R N)=n<\infty$, then the vanishing of $\operatorname{Tor}_i^R(M,N)$ for $1\leq i\leq n$ implies that both $M$ and $N$ have finite projective dimension; see \cite[Theorem 1.4(i)]{OnTheProjectiveDimensionOfTensorProductsOfModules}.
The key to resolving this problem lies in extending and applying their proof techniques.
We first establish two lemmas.

\begin{lemma}\label{setA}
    Let $Q$ be a Noetherian local ring, $x \in Q$ a regular element, and set $R=Q/xQ$. Let $M$ and $N$ be finitely generated $R$-modules and let $n$ be an integer. Then the following hold:
\begin{enumerate}
        \item If $\Tor_i^R(M,N)=0$ for $i=n, n+1$, then $\Tor_{n+1}^Q(M,N)=0$.
        \item If $\Tor_i^Q(M,N)=0$ for $i=n, n+1$, then $\Tor_{n-1}^R(M,N)\cong \Tor_{n+1}^R(M,N)$.
\end{enumerate}    
\end{lemma}

\begin{proof}
    There is a long exact sequence $$ \cdots \to \Tor_n^R(M,N) \to \Tor_{n+1}^Q (M,N) \to \Tor_{n+1}^R (M,N) \to \Tor_{n-1}^R (M,N) \to \Tor_n^Q (M,N) \to \cdots $$ of Tor modules; see \cite[Lemma 4.2]{OnTheDepthOfTensorProductsOverCohenMacaulayRings} for instance. The claim follows immediately from this.
\end{proof}

\begin{lemma}\label{setB}
    Let $Q$ be a Noetherian local ring, $\boldsymbol{x}=x_1, \ldots, x_n\in Q$ a $Q$-regular sequence, $m>n$ an integer, and $R=Q/(\boldsymbol{x})$. Let $M$ and $N$ be finitely generated $R$-modules. If $\Tor_i^R(M,N)=0$ for any $1\le i\le m$ and $\Tor_j^Q(M,N)=0$ for any $j>m$, then $\Tor_i^R(M,N)=0$ for all $i>0$.
\end{lemma}

\begin{proof}
    Set $A_i=Q/(x_1, \ldots, x_i)$ for $0\le i\le n$. Note that $A_0=Q$ and $A_n=R$. By assumption, $\Tor_i^{A_n}(M,N)=0$ for any $1\le i\le m$. It follows from Lemma \ref{setA}(1) by induction on $0\le i\le n$ that $\Tor_j^{A_i}(M,N)=0$ for any $n-i+1\le j\le m$. Together with the other assumption, we obtain $\Tor_j^{A_0}(M,N)=0$ for all $j>n$. We claim $\Tor_j^{A_i}(M,N)=0$ for any $j>n-i$ by induction on $0\le i\le n$. Assume $0<i\le n$. By the induction hypothesis, $\Tor_j^{A_{i-1}}(M,N)=0$ for any $j>n-i+1$. Lemma \ref{setA}(2) induces isomorphisms $$\Tor_{n-i+1}^{A_i}(M,N)\cong \Tor_{n-i+1+2 k}^{A_i}(M,N) \textrm{ and } \Tor_{n-i+2}^{A_i}(M,N)\cong \Tor_{n-i+2+2 k}^{A_i}(M,N)$$ for any integer $k\ge 0$. Since $m>n$ and $i>0$, we have $n-i+2\le m$. By the first part of the proof, $\Tor_{n-i+1}^{A_i}(M,N)=0=\Tor_{n-i+2}^{A_i}(M,N)$, which proves the claim. The case $i=n$ is exactly the statement of the lemma. 
\end{proof}

We are now ready to prove the main result of this section, which improves \cite[Theorem 1.4(i)]{OnTheProjectiveDimensionOfTensorProductsOfModules} when the ring is local.
This can also be viewed as an analogue of Tor-rigidity over complete intersection rings for modules of finite complete intersection dimension.
Following \cite{Completeintersectiondimension}, we define the complexity of a finitely generated module $M$ by $\operatorname{cx}_R M=\inf\{i\in\Z_{\ge 0}\mid \text{there exists } C>0 \text{ such that } \beta_n(M)\le Cn^{i-1} \text{ for all } n\gg 0\}$.

\begin{theorem}\label{sqpd1}
    Let $Q$ be a Noetherian local ring, $\boldsymbol{x}=x_1, \ldots, x_n\in Q$ a $Q$-regular sequence, and $R=Q/(\boldsymbol{x})$. Let $M$ and $N$ be non-zero finitely generated $R$-modules with $\operatorname{pd}_Q (M\otimes_R N)=m<\infty$. If $\Tor_i^R(M,N)=0$ for any $1\le i\le m+n$, then the following hold:
\begin{enumerate}
        \item $\operatorname{pd}_Q M+\operatorname{pd}_Q N= m+n$.
        \item $\Tor_i^R(M,N)=0$ for any $i>0$.
        \item $\operatorname{CI-dim}_R M + \operatorname{CI-dim}_R N = \operatorname{CI-dim}_R(M \otimes_R N)$.
        \item $\operatorname{cx}_R M+\operatorname{cx}_R N=\operatorname{cx}_R(M\otimes_R N)$.
\end{enumerate}
\end{theorem}

\begin{proof}
    If $m=0$, that is, $M\otimes_R N$ is a free $Q$-module, then we must have $n=0$, in other words, $R=Q$. Since the number of generators of $M\otimes_R N$ is the product of those of $M$ and $N$, for the minimal covers $f: R^{\oplus a} \twoheadrightarrow M$ and $g: R^{\oplus b} \twoheadrightarrow N$, $f\otimes g: R^{\oplus a} \otimes_R R^{\oplus b}\twoheadrightarrow M\otimes_R N$ is an isomorphism. Consequently, the surjections $f\otimes \operatorname{Id}_{R^{\oplus b}}: R^{\oplus a} \otimes_R R^{\oplus b}\twoheadrightarrow M\otimes_R R^{\oplus b}$ and $\operatorname{Id}_{R^{\oplus a}}\otimes g: R^{\oplus a} \otimes_R R^{\oplus b} \twoheadrightarrow R^{\oplus a}\otimes_R N$ are also isomorphisms as $(\operatorname{Id}_M\otimes g)\circ(f\otimes \operatorname{Id}_{R^{\oplus b}})=f\otimes g=(f\otimes \operatorname{Id}_N)\circ(\operatorname{Id}_{R^{\oplus a}}\otimes g)$.
    
    We assume $m>0$. Set $A_i=Q/(x_1, \ldots, x_i)$ for $0\le i\le n$; in particular $A_0=Q$ and $A_n=R$. Let $F_N^n$ be a free resolution of $N$ over $A_n$. Proceeding by descending induction on $1\le i\le n$, we use the construction in the proof of \cite[Lemma 4.2]{OnTheDepthOfTensorProductsOverCohenMacaulayRings} to choose a free resolution $F_N^{i-1}$ of $N$ over $A_{i-1}$ such that there exists a short exact sequence
$$
0\to F_N^i[1] \to A_i \otimes_{A_{i-1}} F_N^{i-1} \to F_N^i \to 0
$$ 
of complexes of free $A_i$-modules. Applying $M\otimes_{A_i}(-)$ to this exact sequence, we obtain a short exact sequence  
\begin{equation}\label{sqpd1.1}
0\to X^i[1] \to X^{i-1} \to X^i \to 0,
\end{equation} of complexes of $A_i$-modules, where $X^i=M\otimes_{A_i}F_N^i$. 

    By assumption and descending induction on $0\le i\le n$, Lemma \ref{setA}(1) shows that $\Tor_j^{A_i}(M,N)=0$ for any $n+1-i\le j\le m+n$. 

    For $1\le i\le n$, we consider the following short exact sequence of complexes by truncating \eqref{sqpd1.1}:
\begin{equation}\label{sqpd1.3}
{\small\begin{tikzcd}[column sep=small]
& 0 \arrow[d]
& 0 \arrow[d]
& 0 \arrow[d]
& 0 \arrow[d]
& 
& 0 \arrow[d]
& 0 \arrow[d]
& \\
Y^i:= 0 \arrow[r]
& \ker\alpha^i \arrow[r] \arrow[d]
& X_{m+n}^i \arrow[r, "\alpha^i"] \arrow[d]
& X_{m+n-1}^i \arrow[r] \arrow[d]
& X_{m+n-2}^i \arrow[r] \arrow[d]
& \cdots \arrow[r] 
& X_{1}^i \arrow[r] \arrow[d]
& X_{0}^i \arrow[r] \arrow[d]
& 0 \arrow[d] \\
Z^{i-1}:= 0 \arrow[r]
& \ker\beta^{i-1} \arrow[r] \arrow[d]
& X_{m+n+1}^{i-1} \arrow[r, "\beta^{i-1}"] \arrow[d]
& X_{m+n}^{i-1} \arrow[r] \arrow[d]
& X_{m+n-1}^{i-1} \arrow[r] \arrow[d]
& \cdots \arrow[r]
& X_{2}^{i-1} \arrow[r] \arrow[d]
& X_{1}^{i-1} \arrow[r] \arrow[d]
& X_{0}^{i-1} \arrow[r] \arrow[d]
& 0 \arrow[d]\\
Z^i:= 0 \arrow[r]
& \ker\beta^i \arrow[r]  \arrow[d]
& X_{m+n+1}^i \arrow[r, "\beta^i"] \arrow[d]
& X_{m+n}^i \arrow[r, "\alpha^i"] \arrow[d]
& X_{m+n-1}^i \arrow[r] \arrow[d]
& \cdots \arrow[r] 
& X_{2}^i \arrow[r] \arrow[d]
& X_{1}^i \arrow[r] \arrow[d]
& X_{0}^i \arrow[r]  \arrow[d]
& 0 \\
& 0 
& 0 
& 0 
& 0 
& 
& 0
& 0
& 0
\end{tikzcd}}
\end{equation}
     Note that the exactness in the vertical direction at the ``$\ker$'' terms follows from $\operatorname{H}_{m+n}(Y^i)=\operatorname{H}(X^i_{m+n}\to X^i_{m+n-1}\to X^i_{m+n-2})=\Tor_{m+n-1}^{A_i}(M,N)=0$. (This vanishing of Tor comes from $i>0$ and $m>0$, which imply $n+1-i\le  m+n-1\le m+n$, together with the previous paragraph.) Also, since $\operatorname{H}(X^i_{m+n+1}\xrightarrow{\beta^i} X^i_{m+n}\xrightarrow{\alpha^i} X^i_{m+n-1})=\Tor_{m+n}^{A_i}(M,N)=0$, we get $\im \beta^i=\ker \alpha^i$. By this, the natural homomorphism 
\[
{\small\begin{tikzcd}[column sep=small]
Z^i= 0 \arrow[r]
& \ker\beta^i \arrow[r]  \arrow[d]
& X_{m+n+1}^i \arrow[r, "\beta^i"] \arrow[d]
& X_{m+n}^i \arrow[r, "\alpha^i"] \arrow[d, equal]
& X_{m+n-1}^i \arrow[r] \arrow[d, equal]
& \cdots \arrow[r] 
& X_{1}^i \arrow[r] \arrow[d, equal]
& X_{0}^i \arrow[r] \arrow[d, equal]
& 0 \\
 Y^i[-1]= 0 \arrow[r]
& 0 \arrow[r]
& \ker\alpha^i \arrow[r] 
& X_{m+n}^i \arrow[r, "\alpha^i"] 
& X_{m+n-1}^i \arrow[r] 
& \cdots \arrow[r] 
& X_{1}^i \arrow[r] 
& X_{0}^i \arrow[r] 
& 0
\end{tikzcd}}
\]
    is a quasi-isomorphism.
    
    We prove $\operatorname{pd}_Q Z^i= m+n-i$ by induction on $0\le i\le n$. By assumption, $\Tor_i^{A_n}(M,N)=0$ for any $1\le i\le m+n$, which yields $Z^n \simeq M\otimes_R N$, and thus $\operatorname{pd}_Q Z^n=m$. For $0\le i<n$, we have $Y^{i+1}[-1]\simeq Z^{i+1}$. By \eqref{sqpd1.3}, the equalities $\operatorname{pd}_Q Z^{i+1}= m+n-i-1$ and $\operatorname{pd}_Q Y^{i+1}= m+n-i$ imply $\operatorname{pd}_Q Z^i= m+n-i$. In particular, one has $\operatorname{pd}_Q Z^0= m+n$.

    Let $F$ and $G$ be the minimal free resolutions of $M$ and $N$ over $A_0$, respectively. Since $F\otimes_{A_0} G$ is quasi-isomorphic to $M \otimes_{A_0} F_N^0=X^0$, the soft truncation
$$
0\to \ker\gamma \to (F\otimes_{A_0} G)_{m+n+1}\xrightarrow{\gamma} (F\otimes_{A_0} G)_{m+n} \to  (F\otimes_{A_0} G)_{m+n-1} \to \cdots \to (F\otimes_{A_0} G)_0\to 0
$$
of $F\otimes_{A_0} G$ is isomorphic to $Z^0$ in the derived category by \cite[Proposition 4.2.10]{DerivedCategoryMethodsInCommutativeAlgebra}.
Since all the entries of the differentials of $F\otimes_{A_0} G$ lie in the maximal ideal, the above complex forms a minimal free resolution of $Z^0$ up to degree $m+n$. As $\operatorname{pd}_Q Z^0=m+n$, it follows that $\gamma=0$. As in the proof of \cite[Theorem 1.4(i)]{OnTheProjectiveDimensionOfTensorProductsOfModules}, we conclude that $\operatorname{pd}_Q M\le m+n$ and $\operatorname{pd}_Q N\le m+n$. Combining this with the second paragraph of the proof, we obtain $\operatorname{H}_j(X^0)=\Tor_j^{A_0}(M,N)=0$ for any $j\ge n+1$. In particular, $X^0=M \otimes_Q^{\mathbf{L}} N$ is quasi-isomorphic to $Z^0$. It follows from \cite[Proposition 16.4.17]{DerivedCategoryMethodsInCommutativeAlgebra} that $\operatorname{pd}_Q M+\operatorname{pd}_Q N=\operatorname{pd}_Q(M \otimes_Q^{\mathbf{L}} N)= m+n$. Thus, (1) is proved.

    Since $\Tor_i^R(M,N)=0$ for any $1\le i\le m+n$, $\operatorname{pd}_Q M+\operatorname{pd}_Q N=m+n$, and $m+n>n$, Lemma \ref{setB} states $\Tor_i^R(M,N)=0$ for all $i>0$, that is, (2) holds. By (1), $\operatorname{CI-dim}_R M$, $\operatorname{CI-dim}_R N$, and $\operatorname{CI-dim}_R(M\otimes_R N)$ are finite. Statement (3) is obtained by transforming (1) using the Auslander–Buchsbaum equality for both the projective dimension and the CI-dimension. Finally, we show (4).  It follows from \cite[(8.5) and Theorem 8.6]{Completeintersectiondimension} that the Poincar\'e series $\mathbf{P}_M^R(t)$, $\mathbf{P}_N^R(t)$, and $\mathbf{P}_{M\otimes_R N}^R(t)$ of $M$, $N$, and $M\otimes_R N$ are of the following form:
    \begin{align*}
        \mathbf{P}_M^R(t)&=\frac{p_M(t)}{(1-t)^{\operatorname{cx}_R M}(1+t)^{e_M}}, \ \mathbf{P}_N^R(t)=\frac{p_N(t)}{(1-t)^{\operatorname{cx}_R N}(1+t)^{e_N}}, \\ &\mathbf{P}_{M\otimes_R N}^R(t)=\frac{p_{M\otimes_R N}(t)}{(1-t)^{\operatorname{cx}_R(M\otimes_R N)}(1+t)^{e_{M\otimes_R N}}},
    \end{align*} 
    where $p_M(t), p_N(t), p_{M\otimes_R N}(t)\in\mathbb{Z}[t]$ such that $p_M(\pm 1)\ne 0$, $p_N(\pm 1)\ne 0$, and $p_{M\otimes_R N}(\pm 1)\ne 0$. On the other hand, (2) says $M\otimes_R N=M\otimes_R^{\mathbf{L}}N$. Applying \cite[Proposition 16.4.17]{DerivedCategoryMethodsInCommutativeAlgebra}, we get $\mathbf{P}_{M\otimes_R N}^R(t)=\mathbf{P}_M^R(t)\cdot\mathbf{P}_N^R(t)$; comparing the number of powers of $(1-t)$ in the denominators on both sides yields (4).
    \end{proof}

As a consequence of the above results, we can refine Proposition \ref{C5.5} by weakening the assumption of the vanishing of all positive Tor modules to the vanishing of finitely many Tor modules.

\begin{corollary}
    Let $Q$ be a Noetherian local ring, $x \in Q$ be a regular element, and set $R=Q/xQ$. Let $M$ and $N$ be non-zero finitely generated $R$-modules. If $\operatorname{pd}_Q( M \otimes_R N)<\infty$ and $\Tor_i^R(M,N)=0$ for all $1\le i\le \operatorname{pd}_Q( M \otimes_R N)+1$, then $\operatorname{pd}_R M<\infty$ or $\operatorname{pd}_R N<\infty$.  
\end{corollary}

\begin{proof}
    By Theorem \ref{sqpd1}, we have $\operatorname{cx}_R M+\operatorname{cx}_R N=\operatorname{cx}_R(M\otimes_R N)\le 1$. We see that $\operatorname{cx}_R M=0$ or $\operatorname{cx}_R N=0$ which means $\operatorname{pd}_R M<\infty$ or $\operatorname{pd}_R N<\infty$.
\end{proof}

In particular, if the tensor product has finite complete intersection dimension, then the vanishing of finitely many Tor modules implies that both factors have finite complete intersection dimension.

\begin{corollary} \label{recp}Let $R$ be a local ring and let $M$ and $N$ be non-zero finitely generated $R$-modules. Assume that $\operatorname{CI-dim}_R(M \otimes_R N)<\infty$ and $\Tor_i^R(M,N)=0$ for all $1\leq i \leq \operatorname{CI-dim}_R( M\otimes_R N)+2 \operatorname{cx}_R(M\otimes_R N)$. 
Then the following hold:
\begin{enumerate}[(1)]
        \item $\Tor_i^R(M,N)=0$ for any $i>0$.
    
        \item $\operatorname{CI-dim}_R M + \operatorname{CI-dim}_R N = \operatorname{CI-dim}_R(M \otimes_R N)$.
        \item $\operatorname{cx}_R M+\operatorname{cx}_R N=\operatorname{cx}_R(M\otimes_R N)$.
\end{enumerate}
\end{corollary}

\begin{proof}  Set $n:=\operatorname{CI-dim}_R(M \otimes_R N)<\infty$.  By \cite[(5.10)]{Completeintersectiondimension}, there is a quasi-deformation $R \to R^\prime \leftarrow Q$ of codimension $c:=\operatorname{cx}_R(M \otimes_R N)$ such that $\operatorname{pd}_Q((M \otimes_R N) \otimes_R  R^\prime)<\infty$. In addition, as $\operatorname{CI-dim}_R (M \otimes_R N)=\operatorname{pd}_Q((M \otimes_R R^\prime) \otimes_{R^\prime} (N \otimes_R R^\prime))-\operatorname{pd}_Q R^\prime$, then   $$\operatorname{pd}_Q( (M \otimes_R R^\prime) \otimes_{R^\prime} (N \otimes_R R^\prime))=n+c.$$  From the Tor vanishing assumption, note that $\Tor_i^{R^\prime}(M \otimes_R R^\prime,N \otimes_R R^\prime)=0$ for all $1\leq i \leq n+2c$. Now,  the required conclusions follow from Theorem \ref{sqpd1}.
\end{proof}

We also record the dual result for injective dimension.

\begin{corollary}\label{CIdimT} Let $R$ be a  local ring of dimension $d$, and let $M$ and $N$ be non-zero finitely generated $R$-modules such that $\operatorname{CI-id}_R(M \otimes_R N)<\infty$ and $\operatorname{Gid}_R N<\infty$. If $\Tor_i^R(M,N)=0$ for $1\leq i \leq d-\depth(M \otimes_R N)+ 2\operatorname{codepth} R$, then $\operatorname{CI-dim}_R M<\infty$ and $\operatorname{CI-id}_R N<\infty$. 
\end{corollary}

\begin{proof} 
    We have that $R$ is Cohen--Macaulay. Passing to completion of $R$ if necessary, we can assume that $R$ is complete. Set $L=\Hom_R(\omega,N)$. Applying Theorem \ref{mainteo2}, we get 
\begin{itemize}
\item $M \otimes_R L\cong \Hom_R(\omega, M \otimes_R N)$, and thus $\operatorname{CI-dim}_R(M \otimes_R L)<\infty$.
\item $\Tor_i^R(M, L)=0$ for all $1 \leq i \leq d-\depth_R (M \otimes_R N)+2 \operatorname{codepth} R$.
\end{itemize}
One has
\begin{align*}
\operatorname{CI-dim}_R(M \otimes_R L)+2\operatorname{cx}_R(M \otimes_R L)
&=d-\depth_R (M \otimes_R L)+2\operatorname{cx}_R (M \otimes_R L)\\
&\leq d-\depth_R (M \otimes_R N)+2\operatorname{codepth} R.
\end{align*}
By Corollary \ref{recp}, $\operatorname{CI-dim}_R M$ and $\operatorname{CI-dim}_R L$ are both finite. Consequently, $\operatorname{CI-id}_R N<\infty$. 
\end{proof}

\section{Examples}

In this section, we provide concrete examples to illustrate the main results of the paper and to demonstrate how the finiteness of the homological dimensions of $\operatorname{Tor}$ modules interacts with that of the underlying modules. In particular, these examples show how our finiteness criteria can be applied in explicit settings and establish a duality principle that relates constructions for homological projective dimensions to those for homological injective dimensions.

We begin with a basic example involving the Koszul complex, which illustrates the finiteness criteria in Theorem~\ref{cor1}(1) and (2) when all $\operatorname{Tor}$ modules are direct sums of copies of a single module.

\begin{example}
	Let $(R, \mathfrak{m})$ be a  local ring, and let $\underline{x}=x_1, \ldots, x_c \subset \mathfrak{m}$ be an $R$-regular sequence. Then the Koszul complex $K(\underline{x})$ is a free resolution of $R/\underline{x}R$. Let $M$ be an $R$-module such that $\underline{x}M=0$. Then $\Tor_i^R(R/\underline{x}R, M)\cong M^{\binom{c}{i}}$ for $i=0, \ldots, c$, and $\Tor_i^R(R/\underline{x}R, M)=0$ for all $i>c$. In particular, $M$ has finite $\operatorname{H-dim}$ (resp.\ $\operatorname{Hid}$) if and only if $\Tor_i^R(R/\underline{x}R, M)$ has finite $\operatorname{H-dim}$ (resp.\ $\operatorname{Hid}$) for all (or equivalently, some) $0\leq i \leq c$. 
\end{example}

In the next two examples, we construct modules $M$ and $N$ with $\pd_R N < \infty$ whose $\operatorname{Tor}$ modules have distinct structures across different homological degrees. These constructions illustrate the sharp threshold in Theorem~\ref{cor1}(2) and Corollary~\ref{re21}, showing how the finiteness of homological dimensions for $\Tor_i^R(M,N)$ up to $s = \min\{\operatorname{Rfd}_R M, \operatorname{Rfd}_R N\}$ governs the homological behavior of $M$.

\begin{example} \label{ex2}
	Let $(R, \mathfrak{m})$ be a Noetherian local ring, and let $x, y, z \in \mathfrak{m}$ be elements such that any two of them form a regular sequence on $R$. Let $M$ be a finitely generated $R$-module such that $xM=0$ and $y,z$ are regular elements on $M$ (e.g., $M=R/xR$). Since $y$, $z$, and $yz$ are all $M$-regular, $\operatorname{H-dim}_R M$ is finite if and only if $\operatorname{H-dim}_RM/yM$, $\operatorname{H-dim}_RM/zM$, and $\operatorname{H-dim}_RM/yzM$ are all finite (or equivalently, at least one of them is finite). Set $N=R/I$, where $I=(xy, xz, yz)R$. We claim that:
	\begin{itemize}
		\item $N$ has finite projective dimension.
		\item $M\otimes_R N\cong M/yzM$ and $\Tor_1^R(M,N)\cong M/yM\oplus M/zM$.
		\item $\Tor_i^R(M,N)=0$ for all $i\ge 2$.
	\end{itemize}
	Indeed, since every prime ideal $\mathfrak{p}$ containing $I$ contains at least two of $x$, $y$, and $z$, we have $\depth R_\mathfrak{p} \ge 2$, which implies $\operatorname{grade} I\ge 2$; see \cite[Proposition 1.2.10]{BH} for instance. By the Hilbert--Burch theorem, $N$ admits the following minimal free resolution:
	\begin{equation}\label{resR/I}
		\small
		\begin{tikzcd}[ampersand replacement=\&, column sep=large]
			0 \arrow[r]
			\& R^{\oplus 2}
			\arrow[r, "{\left(\begin{smallmatrix}
					z & 0\\
					-y & y\\
					0 & -x
				\end{smallmatrix}\right)}"]
			\& R^{\oplus 3}
			\arrow[r, "{(xy\;xz\;yz)}"]
			\& R
			\arrow[r]
			\& R/I
			\arrow[r]
			\& 0 .
		\end{tikzcd}
	\end{equation}
	Applying $M\otimes_R(-)$ to \eqref{resR/I}, the entries involving $x$ vanish, yielding a commutative diagram with exact columns:
	\[
	\small
	\begin{tikzcd}[ampersand replacement=\&, column sep=large]
	{\llap{$A:=($}0}
	\arrow[r]
	\&
	0
	\arrow[r]
	\arrow[d]
	\&
	M
	\arrow[r, "yz"]
	\arrow[d, "{\left(\begin{smallmatrix}0\\0\\1\end{smallmatrix}\right)}"]
	\&
	M
	\arrow[r]
	\arrow[d, equal]
	\&
	0)
	\\
	{\llap{$M\otimes_R^{\mathbf L}N=($}0}
	\arrow[r]
	\&
	M^{\oplus 2}
	\arrow[r, "{\left(\begin{smallmatrix}
		z & 0\\
		-y & y\\
		0 & 0
		\end{smallmatrix}\right)}"]
	\arrow[d, "{\left(\begin{smallmatrix}
		1&0\\
		-1&1
		\end{smallmatrix}\right)}"', "{\rotatebox{90}{$\cong$}}"]
	\&
	M^{\oplus 3}
	\arrow[r, "{(0\;0\;yz)}"]
	\arrow[d, "{\left(\begin{smallmatrix}1&0&0 \\ 0&1&0\end{smallmatrix}\right)}"]
	\&
	M
	\arrow[r]
	\arrow[d]
	\&
	0)
	\\
	{\llap{$B:=($}0}
	\arrow[r]
	\&
	M^{\oplus 2}
	\arrow[r, "{\left(\begin{smallmatrix}
		z&0\\
		0&y
		\end{smallmatrix}\right)}"]
	\&
	M^{\oplus 2}
	\arrow[r]
	\&
	0
	\arrow[r]
	\&
	0) .
	\end{tikzcd}
	\]
	The short exact sequence of complexes $0\to A\to M\otimes_R^{\mathbf L} N\to B\to 0$ induces the long exact sequence in homology:
	$$
	\cdots \to 0=H_1(A) \to H_1(M\otimes_R^{\mathbf L} N) \to H_1(B)\to H_0(A) \xrightarrow{\cong} H_0(M\otimes_R^{\mathbf L} N) \to H_0(B)=0.
	$$ 
	Consequently, $\Tor_0^R(M,N)\cong H_0(A)=M/yzM$, $\Tor_1^R(M,N)\cong H_1(B)=M/yM\oplus M/zM$, and $\Tor_i^R(M,N)=0$ for all $i\ge 2$.
\end{example}

While Example~\ref{ex2} exhibits non-vanishing $\Tor$ modules up to degree $1$, the following example provides a family of modules where $\Tor_2^R(M,N)$ is also non-zero and directly controls the finiteness of the homological dimensions of $M$ and all other $\Tor$ modules, further illustrating Theorem~\ref{cor1}(2).

\begin{example} \label{ex3}
	Let $(R, \mathfrak{m})$ be a  local ring, and let $L$ be a finitely generated $R$-module. Let $x, y \in \mathfrak{m}$ be a regular sequence on both $R$ and $L$, and let $m, n$ be positive integers. Set $I=(x,y)$, $M=L/I^mL$, $N=R/I^n$, $a=\min\{m,n\}$, and $b=\max\{m,n\}$. Then we claim that:
	\begin{itemize}
		\item $N$ has finite projective dimension;
		\item $M\otimes_R N\cong L/I^aL$ and $\Tor_2^R(M,N)\cong (I^{a-1}L/I^a L)^{\oplus b}$, and there exists an exact sequence 
		$$0\to (I^{a-1}L/I^a L)^{\oplus b}\to (L/I^a L)^{\oplus b}\to (L/I^a L)^{\oplus b+1}\to \Tor_1^R(M,N)\to 0;$$
		\item $\Tor_i^R(M,N)=0$ for all $i\ge 3$.
	\end{itemize}
	In particular, $\operatorname{H-dim}_R L$ is finite if and only if $\operatorname{H-dim}_R \Tor_2^R(M,N) $ is finite; in this case, $\operatorname{H-dim}_R M$ and $\operatorname{H-dim}_R \Tor_i^R(M,N) $ are also finite for all $i \ge 0$.

    In what follows, we show that the above claims hold.
	Since $x,y$ is a regular sequence on $R$ (resp.\ $L$), the quotient $I^s/I^{s+1}$ (resp.\ $I^sL/I^{s+1}L$) is isomorphic to a finite direct sum of copies of $R/I$ (resp.\ $L/IL$) for each $s\ge 0$; see \cite[Theorem 1.1.8]{BH} for instance. For any fixed $s>0$, considering the $I$-adic filtration and certain induced short exact sequences shows that $\pd_RR/I^s = 2$, and that $\operatorname{H-dim}_R L$ is finite if and only if $\operatorname{H-dim}_RI^{s-1}L/I^s L$ is finite, in which case $\operatorname{H-dim}_RL/I^t L$ is finite for all $t>0$. It therefore remains to establish the asserted isomorphism and exact sequence for $\Tor$. 
		
	Since $\Tor_i^R(L,R/I)=0$ for all $i>0$, we have $L\otimes_R^{\mathbf L} R/I^s\simeq L\otimes_R R/I^s$ for all $s>0$, whence 
		$$
		M\otimes_R^{\mathbf L} N \simeq R/I^m\otimes_R^{\mathbf L} L\otimes_R^{\mathbf L} R/I^n \simeq (R/I^m)\otimes_R^{\mathbf L} (L/I^nL).
		$$
	By symmetry, we may assume without loss of generality that $m\le n$ (so $a=m$ and $b=n$). By the Hilbert--Burch theorem, $N$ admits a free resolution $0\to R^{\oplus n}\xrightarrow{\phi} R^{\oplus n+1}\xrightarrow{\psi} R\to N\to 0$, where
		\[
		\phi=
		{\tiny
			\begin{pmatrix}
			y & 0 & 0 & \cdots & 0\\
			-x & y & 0 & \cdots & 0\\
			0 & -x & y & \cdots & 0\\
			\vdots & \vdots & \vdots & \ddots & \vdots\\
			0 & 0 & 0 & \cdots & y\\
			0 & 0 & 0 & \cdots & -x
			\end{pmatrix}}\
		\text{ and }\ \psi=(x^n \ x^{n-1}y \cdots xy^{n-1} \ y^n).
		\]
	Since $m\le n$, the induced map $M\otimes_R \psi$ is zero, which implies that $M\otimes_R N\cong M=L/I^mL$ and yields an exact sequence  
	    $$0\to \Tor_2^R(M,N)\to (L/I^mL)^{\oplus n}\xrightarrow{M\otimes_R \phi} (L/I^mL)^{\oplus n+1}\to \Tor_1^R(M,N)\to 0.$$ 
		
	To prove that $\ker(M\otimes_R \phi) = (I^{m-1}L/I^m L)^{\oplus n}$, consider the associated graded ring $A=\operatorname{gr}_I(R)$ with respect to $I$. By \cite[Theorem 1.1.8]{BH}, the initial forms $\bar{x}, \bar{y}\in I/I^2$ form an $A$-regular sequence, giving an exact sequence of graded $A$-modules
		$$0\to A^{\oplus n}[-n-1]\xrightarrow{\Phi} A^{\oplus n+1}[-n]\xrightarrow{\Psi} A\to \bigoplus_{i=0}^{n-1} A_i\to 0$$
	having the same matrix representation as $\phi$ and $\psi$. Since every homogeneous component of each module in this sequence is a free $R/I$-module, applying $L\otimes_R (-)$ preserves exactness. Moreover, for each $s\ge 0$, the degree $s+n+1$ component of $L\otimes_R \Phi$ is the injective map $\phi_s\colon (I^sL/I^{s+1}L)^{\oplus n} \to (I^{s+1}L/I^{s+2}L)^{\oplus n+1}$ defined by the same matrix as $\phi$. Let $z \in L^{\oplus n}$ be a representative of an element in $\ker (M\otimes_R \phi)$. If $z \in I^s L^{\oplus n}$ with $m \geq s+2$, the injectivity of $\phi_s$ forces $z \in I^{s+1}L^{\oplus n}$. Repeating this argument inductively gives $z \in I^{m-1}L^{\oplus n}$, proving that $\ker (M\otimes_R \phi) \subseteq (I^{m-1}L/I^m L)^{\oplus n}$. The reverse inclusion is immediate.
\end{example}

Before presenting our final example, we refer the reader to Proposition \ref{porw}. In the next example, we illustrate that proposition by adapting the construction from Example~\ref{ex2} to simultaneously produce tensor products of finite homological projective dimension and dual tensor products of finite homological injective dimension.

\begin{example} \label{ex4}
	Using the construction in Example~\ref{ex2}, we can build explicit examples illustrating Proposition~\ref{porw}. Let $(R, \mathfrak{m})$ be a Cohen--Macaulay local ring of dimension $d$ with canonical module $\omega$, and let $x, y, z \in \mathfrak{m}$ be elements such that any two of them form a regular sequence on $R$. For a finitely generated $R$-module $X$, set $X^\dagger=\Ext_R^{d-\depth X}(X, \omega)$. Let $L$ be a finitely generated $R$-module with $\operatorname{H-dim}_R L=0$. Set $M=R/xR$ and $N=L/IL$, where $I=(xy, xz, yz)R$. Then we claim that:
	\begin{itemize}
		\item $N$, $M\otimes_R N$, and $\operatorname{Tr} M \otimes_R N^\dagger$ are Cohen--Macaulay of dimension $d-2$.
		\item $\operatorname{H-dim}_R N<\infty$, $\operatorname{H-dim}_R(M\otimes_R N)<\infty$, and $\operatorname{Hid}_R(\operatorname{Tr} M \otimes_R N^\dagger)<\infty$.
		\item $M\otimes_R N\cong L/(x, yz)L$ and $\operatorname{Tr} M \otimes_R N^\dagger\cong L^\dagger/(x,y)L^\dagger\oplus L^\dagger/(x,z)L^\dagger$.
	\end{itemize}
	Indeed, it is clear that $M\otimes_R N\cong L/(x, yz)L$ is Cohen--Macaulay of dimension $d-2$ and has finite $\operatorname{H-dim}$, since $x, yz$ is an $L$-regular sequence. By standard properties of modules of finite projective dimension and maximal Cohen--Macaulay modules, we have $N\cong R/I \otimes_R L\simeq R/I \otimes_R^{\mathbf L} L$; see \cite[Theorem 5.3.10]{Christensen} for instance. Tensoring \eqref{resR/I} with $L$ yields $\operatorname{H-dim}_R N<\infty$ and $\depth_R N\ge \depth L-2 = \dim R-\operatorname{grade} I \ge \dim R/I \ge \dim_R N$, so $N$ is Cohen--Macaulay of dimension $d-2$. To compute $\operatorname{Tr} M \otimes_R N^\dagger$, consider the following quasi-isomorphisms:
	\begin{align*}
		N^\dagger[-2] \simeq \RHom_R(N,\omega) \simeq \RHom_R(R/I \otimes_R^{\mathbf L} L,\omega) &\simeq \RHom_R(R/I, \RHom_R(L,\omega)) \\
		&\simeq \RHom_R(R/I, L^\dagger),
	\end{align*}
	where the first and last isomorphisms follow from duality for Cohen--Macaulay modules. Computing the rightmost term using the projective resolution \eqref{resR/I}, we obtain 
	$$N^\dagger\cong \coker \left(
	\begin{tikzcd}[ampersand replacement=\&, column sep=large]
	(L^\dagger)^{\oplus 3}
	\arrow[r, "{\left(\begin{smallmatrix}
		z & -y& 0\\
		0 & y& -x
		\end{smallmatrix}\right)}"]
	\& (L^\dagger)^{\oplus 2}
	\end{tikzcd}\right).$$
	Since $\operatorname{Tr} M \cong R/xR$, we conclude that $\operatorname{Tr} M \otimes_R N^\dagger\cong L^\dagger/(x,y)L^\dagger\oplus L^\dagger/(x,z)L^\dagger$. Finally, $\operatorname{Hid}_R(\operatorname{Tr} M \otimes_R N^\dagger)<\infty$ follows from the fact that $L^\dagger$ is maximal Cohen--Macaulay of finite $\operatorname{Hid}$ and $x,y$ and $x,z$ are regular sequences on $L^\dagger$.
\end{example}

\begin{acknowledgment}
Kaito Kimura was supported by JSPS Overseas Research Fellowships.  Victor H. Jorge-Pérez was supported by CNPq-Brazil, grant 304851/2025-6 and -FAPESP-Brazil, grant 2025/21618-0. Victor D. Mendoza Rubio was supported by São Paulo Research Foundation (FAPESP) under grants 2022/03372-5 and 2025/19657-7. He also thanks Souvik Dey and Paulo Martins for discussions about this work.
\end{acknowledgment}

\begin{AIDisclosure} No generative AI tools were used to obtain the results in this paper.
\end{AIDisclosure}

\bibliographystyle{plain}
\bibliography{references}
\end{document}